\documentclass[12pt,reqno]{amsart}
\usepackage[a4paper,margin=1in]{geometry}
\usepackage{mathtools,amssymb,amsthm,booktabs}
\usepackage[expansion=false]{microtype}
\usepackage{tikz}
\usepackage[hidelinks]{hyperref}
\newtheorem{theorem}{Theorem}[section]
\newtheorem{proposition}[theorem]{Proposition}
\newtheorem{lemma}[theorem]{Lemma}

\newtheorem{example}[theorem]{Example}
\newtheorem{remark}[theorem]{Remark}
\newcommand{\bC}{\mathbb C}
\newcommand{\bR}{\mathbb R}
\newcommand{\bE}{\mathbb E}
\newcommand{\cA}{\mathcal A}
\newcommand{\cB}{\mathcal B}
\newcommand{\cC}{\mathcal C}
\newcommand{\cD}{\mathcal D}
\newcommand{\cH}{\mathcal H}
\newcommand{\cJ}{\mathcal J}
\newcommand{\cK}{\mathcal K}
\newcommand{\cL}{\mathcal L}
\newcommand{\cM}{\mathcal M}
\newcommand{\cN}{\mathcal N}
\newcommand{\cR}{\mathcal R}
\newcommand{\cV}{\mathcal V}
\newcommand{\II}{\mathrm{II}_1}
\newcommand{\Tr}{\operatorname{Tr}}
\newcommand{\supp}{\operatorname{supp}}
\newcommand{\tp}{\mathsf T}
\allowdisplaybreaks[2]
\title[Indices of irreducible subfactors of the hyperfinite factor]
{A half-line of indices of irreducible subfactors\\ of the hyperfinite $\II$ factor}
\author{Jincheng Wan}
\address{Jincheng Wan, Tsinghua University, Beijing}
\email{wanjc23@mails.tsinghua.edu.cn}
\author{Jinsong Wu}
\address{Jinsong Wu, Beijing Institute of Mathematical Sciences and Applications,
Beijing, 101408, China}
\email{wjs@bimsa.cn}
\date{}
\hypersetup{pdftitle={A half-line of indices of irreducible subfactors of the hyperfinite II1 factor},
  pdfauthor={Jincheng Wan and Jinsong Wu}}

\begin{document}

\begin{abstract}
We prove that the set of Jones indices of irreducible subfactors of
the hyperfinite $\II$ factor contains the half-line $[16,\infty)$.
This answers the density question of Jones, Morrison, and Snyder
and the interval question discussed by Bisch and C\'aceres.
We obtain the subfactors as limits of finite-dimensional
inclusions with summable errors in the commuting square condition.
The construction uses a bipartite graph with at
least ten leaves at each row vertex and an array of projections
with prescribed row and column sums.
\end{abstract}
\maketitle

\section{Introduction}

Let $\cR$ be the hyperfinite $\II$ factor with separable predual.
In 1983, Jones \cite{Jones} proved that the possible finite indices of
subfactors of $\cR$ are
\[
 \left\{4\cos^2\frac{\pi}{n}\,\middle|\, n=3,4,\ldots\right\}
 \cup [4,\infty).
\]
Jones' construction for arbitrary index greater than $4$ gives
nontrivial relative commutants. Connes asked which values occur
when the relative commutant is trivial, as recorded by Jones
\cite[Problem~1]{Jones}. Following Popa \cite[p.~152]{Popa}, we write
\[
 \cC(\cR)=\{[\cR:\cN]\mid \cN\subset\cR\text{ is a subfactor},
 \ \cN'\cap\cR=\bC1,\ [\cR:\cN]<\infty\}.
\]

Schou \cite{Schou} studied the relation between these indices and
the norms of bipartite graphs. Bisch \cite{Bisch} used a commuting
square associated with an infinite graph to realize the index $\frac{9}{2}$.
Stojanovic \cite[Theorem~2.12]{Stojanovic} obtained the indices
$n+\frac{1}{n-2}$ for $n=5,6,7,9$. Popa \cite[Section~6.2.1]{Popa} asked
whether $\cC(\cR)$ coincides with the set of squared norms of
finite or infinite bipartite graphs.

One aspect of Connes' problem is the size of $\cC(\cR)$.
Jones \cite[Section~5.3]{Jones} explained that one of his motivations
was to decide whether a continuum of distinct index values can occur.
Jones, Morrison, and Snyder \cite[Question~4.2]{JMS} asked whether
$\cC(\cR)$ is dense in some nontrivial interval.
Bisch and C\'aceres \cite[p.~1]{BC} noted that it was still unknown
whether $\cC(\cR)$ contains a nontrivial interval or even a single
transcendental number. We answer both interval questions by proving
that $\cC(\cR)$ contains an entire half-line.

\begin{theorem}\label{thm:main}
For every real number $\lambda\geq 16$, there exists an irreducible
subfactor $\cN$ of $\cR$ such that $[\cR:\cN]=\lambda$. In particular,
\[
                       [16,\infty)\subset\cC(\cR).
\]
\end{theorem}

The endpoint $16$ comes from comparing the number of leaves
available in a graph with the number needed to construct the
embeddings. Write $\lambda=M+f$, where $M=\lfloor\lambda\rfloor$.
In Lemma~\ref{lem:graph} we construct a bipartite graph with
incidence matrix $G$ and a strictly positive unit vector $h$ such
that
\[
 GG^\tp h=\lambda h,\qquad
 L_a\geq M-6\quad\text{at every row vertex }a.
\]
Here $L_a$ counts the columns supported only at $a$, called
leaves. The other columns join three or four vertices and are
called bridges. To construct the embeddings we use the leaves
as row and column labels of an array of projections.
Lemma~\ref{lem:cost} and the labeling argument in
Sections~\ref{sec:names} and~\ref{sec:bases} show that ten labels
suffice. The two estimates are compatible as soon as
\[
                          M-6\geq10.
\]
For integral $\lambda$, including $16$ itself, we use only leaves.
We expect that the lower bound on $\lambda$ in
Theorem~\ref{thm:main} can be improved, although the present
construction does not reach $4$.

In the abstract of their 2015 paper \cite{MK}, Mashood and Khoshkam
stated that $\cC(\cR)$ contains the half-line $[37.0037,\infty)$.
There is a difficulty with the argument as written. At the beginning
of \cite[Section~2, p.~44]{MK}, the authors take projections $P_1$
and $P_2=1-P_1$ in $Q=\{e\}'\cap N$. It follows that
\[
 P_1eP_2=eP_1P_2=eP_1(1-P_1)=0 .
\]
The construction there requires $P_1eP_2\ne0$. Our proof is
independent of \cite{MK}.

We separate the computation of the index from the construction
of the embeddings. Suppose that $\cA_n\subset\cB_n$ increase to
an inclusion $\cN\subset\cM$ of $\II$ factors and that at each
finite stage
\[
 \bE_{\cA_n}(z)\geq\lambda^{-1}z\quad(z\in(\cB_n)_+),\qquad
 \bE_{\cA_n}(p_n)=\lambda^{-1}1
\]
for some projection $p_n\in\cB_n$. The inequality passes to the
limit and gives $[\cM:\cN]\leq\lambda$ by the Pimsner--Popa formula.
For the reverse bound we only need
\[
 \|\bE_{\cN}(p_n)-\bE_{\cA_n}(p_n)\|_2\longrightarrow0,
\]
since $\tau(p_n)=\lambda^{-1}$ for every $n$. Thus we can allow
summable errors in the commuting square condition.

The same graph specifies the inclusions at all finite stages.
Choosing one leaf at each vertex gives $p_n$. A fixed leaf at
the root also gives a column of the stochastic matrix between
successive relative commutants whose entries are bounded below
by a positive constant independent of $n$. Iterating the
conditional expectations then forces the relative commutant
in the limit to be trivial.

For the embeddings we impose one unitarity condition exactly
and the other up to a small error on finitely many blocks.
After normalization and a choice of phases, each bridge gives
vectors supported on one coordinate and pairs of the form
\[
                 \sqrt{x}\,e_v\ \pm\ \sqrt{1-x}\,e_{v+1}.
\]
Call the boundary between $v$ and $v+1$ a cut. The off-diagonal
entries of the two rank-one projections cancel, and the pair
contributes $2x$ on the left and $2(1-x)$ on the right.
For the rows and columns separately, the total contribution
at any coordinate is less than seven. Rounding the contributions to whole labels,
including any extra label needed to match rows and columns,
costs less than two at each neighboring cut. Since there are
at most two such cuts, the number of labels required is an
integer strictly less than $7+2+2=11$.

To see how the two conditions interact, sum the left weights
$x$ at a cut separately for the row and column families.
Taking the trace on the first $v$ coordinates shows that the
fractional parts agree or differ by $\frac{1}{2}$. For equal fractional
parts a common perpendicular suffices whenever a line remains.
If they differ, we need one extra coordinate at each end.
If both fractions are positive, each family supplies one of the
coordinates and Lemma~\ref{lem:two-plane} gives a $3\times3$
array completing both families. If one fraction is zero, both
coordinates come from that family.

In Section~\ref{sec:finite} we give the approximation criterion.
Section~\ref{sec:graph} constructs the graph and the multiplicities.
We defer the proof of square summability to Appendix~\ref{app:returns}.
In Section~\ref{sec:lin} we reduce the construction of the
embeddings to an array of projections and solve the problem at
a single cut. Sections~\ref{sec:names} and~\ref{sec:bases} show that
these solutions can be realized simultaneously. We prove
Theorem~\ref{thm:main} in Section~\ref{sec:proof}.

\section*{Acknowledgements}
J.~Wu was supported by grants from the Beijing Institute of Mathematical
Sciences and Applications and by the National Natural Science
Foundation of China (Grant No.~12371124).

\section{Finite-dimensional approximations}\label{sec:finite}

All inclusions in this paper are unital and trace preserving.
We denote by $\tau$ the normalized trace, by $\bE_{\cA}$ the
trace-preserving conditional expectation onto $\cA$, and by $\Tr$
the unnormalized matrix trace. For an inclusion $\cN\subset\cM$
of $\II$ factors, the Pimsner--Popa formula
\cite[Theorem~2.2]{PP} gives
\begin{equation}\label{eq:pp}
 [\cM:\cN]^{-1}=\max\{c\geq0\mid
 \bE_{\cN}(z)\geq cz\ \text{for all }z\in\cM_+\},
\end{equation}
where $\infty^{-1}=0$.

For an increasing sequence of commuting squares, Pimsner and Popa
\cite[Proposition~2.6]{PP} showed that the optimal constants at the
finite stages converge to the constant in (\ref{eq:pp}).
Here we allow summable errors. To recover the lower bound on the
index it suffices to control the expectation of one projection at
each stage. We first use condition (\ref{cond:mix}) to prove
irreducibility.

\begin{proposition}\label{prop:limit}
Let $\cA_n\subset\cB_n$, $n\geq0$, be inclusions of finite-dimensional
tracial von Neumann algebras with faithful traces such that
$\cA_n\subset\cA_{n+1}$ and $\cB_n\subset\cB_{n+1}$. Suppose that
$\dim\cA_n\to\infty$ and $\cA_n'\cap\cB_n=\ell^\infty(\Omega_n)$.
Write $S_n$ for the stochastic matrix of the restriction
\[
 \bE_{\cB_n}\colon\cA_{n+1}'\cap\cB_{n+1}
                   \longrightarrow \cA_n'\cap\cB_n .
\]
Assume that the following conditions hold for some $\lambda>1$.
\begin{enumerate}
\item\label{cond:mix} There exists $\gamma>0$ such that for every $n\geq0$ some
$\omega_{n+1}\in\Omega_{n+1}$ satisfies
$S_n(\omega,\omega_{n+1})\geq\gamma$ for all $\omega\in\Omega_n$.
\item\label{cond:error} There exist $\varepsilon_n>0$ with $\sum_n\varepsilon_n<\infty$
such that
\[
 \|\bE_{\cA_{n+1}}(z)-\bE_{\cA_n}(z)\|_2
       \leq\varepsilon_n\|z\|,\qquad z\in\cB_n .
\]
\item\label{cond:index} For every $n$, $\bE_{\cA_n}(z)\geq\lambda^{-1}z$ for
$z\in(\cB_n)_+$, and there exists a projection $p_n\in\cB_n$ with
$\bE_{\cA_n}(p_n)=\lambda^{-1}1$.
\end{enumerate}
Then the tracial weak closures $\cN=(\bigcup_n\cA_n)''\subset
\cM=(\bigcup_n\cB_n)''$ are hyperfinite $\II$ factors,
$\cN'\cap\cM=\bC1$ and $[\cM:\cN]=\lambda$.
\end{proposition}

\begin{proof}
We take both closures in the tracial GNS representation of
$\bigcup_n\cB_n$. The trace vector is separating since it is cyclic
for right multiplication. For $u\in\cA_n$ and $z\in\cM$,
\[
 [u,\bE_{\cB_n}(z)]=\bE_{\cB_n}([u,z]).
\]
Thus the restriction defining $S_n$ is well defined, positive and
unital. For $z\in\cN'\cap\cM$, the tower property gives
\[
 f_n=\bE_{\cB_n}(z)\in\ell^\infty(\Omega_n),\qquad
 f_n=S_nf_{n+1}.
\]
A similar recursion for elements of a relative commutant occurs in
the proof of Neshveyev and Yamashita \cite[Proposition~3.3]{NY}.
Here $S_n$ varies with $n$. We use the Doeblin contraction argument
for a common column, as in Gaubert and Qu \cite[Section~1]{GQ}.
Taking $0<\gamma<1$ in condition (\ref{cond:mix}), we have for every $\omega\in\Omega_n$
\[
 \frac{f_n(\omega)-\gamma f_{n+1}(\omega_{n+1})}{1-\gamma}
       \in\operatorname{conv} f_{n+1}(\Omega_{n+1}).
\]
Since a set and its convex hull have the same diameter, iteration gives
\[
 \operatorname{diam} f_n(\Omega_n)
 \leq (1-\gamma)^k\operatorname{diam} f_{n+k}(\Omega_{n+k})
 \leq 2(1-\gamma)^k\|z\|.
\]
Letting $k\to\infty$ gives $f_n=\tau(z)1$. Since $f_n\to z$ in
$L^2$, we have
\[
 Z(\cN),\, Z(\cM)\subset\cN'\cap\cM=\bC1.
\]
Both algebras are infinite dimensional since $\dim\cA_n\to\infty$.
They are hyperfinite $\II$ factors with separable predual, hence
isomorphic to $\cR$ by Murray and von Neumann \cite{MvN}.

For the upper bound we follow \cite[Proposition~2.6(i)]{PP}.
Applying condition (\ref{cond:index}) to $\bE_{\cB_n}(z)$ for $z\in\cM_+$ gives
\[
 \bE_{\cA_n}(z)=\bE_{\cA_n}(\bE_{\cB_n}(z))
                  \geq\lambda^{-1}\bE_{\cB_n}(z).
\]
Passing to the $L^2$ limit gives $\bE_{\cN}(z)\geq\lambda^{-1}z$.

For the reverse bound, fix $z\in\cB_n$ with $\|z\|\leq1$.
Since $z\in\cB_k$ for $k\geq n$, condition (\ref{cond:error}) gives
\begin{align*}
 \|\bE_{\cN}(z)-\bE_{\cA_n}(z)\|_2
 &\leq\sum_{k=n}^\infty
       \|\bE_{\cA_{k+1}}(z)-\bE_{\cA_k}(z)\|_2\\
 &\leq\sum_{k=n}^\infty\varepsilon_k\longrightarrow0 .
\end{align*}
For the role of approximate commuting squares in finite-dimensional
approximation of a given inclusion, see Pimsner and Popa
\cite{PP91}. Here the estimate is uniform on the unit ball of
$\cB_n$, so we can take $z=p_n$ even though the projection varies
with $n$. By condition (\ref{cond:index}),
\begin{equation}\label{eq:pn}
 \tau(p_n)=\lambda^{-1},\qquad
 \|\bE_{\cN}(p_n)-\lambda^{-1}1\|_2
 \leq\sum_{k=n}^\infty\varepsilon_k\longrightarrow0 .
\end{equation}
If $\bE_{\cN}(z)\geq cz$ for all $z\in\cM_+$, then (\ref{eq:pn}) gives
\[
 c\lambda^{-1}=c\tau(p_n)
 \leq\tau(p_n\bE_{\cN}(p_n))
 =\|\bE_{\cN}(p_n)\|_2^2\longrightarrow\lambda^{-2}.
\]
Thus $c\leq\lambda^{-1}$. The Pimsner--Popa formula (\ref{eq:pp})
gives $[\cM:\cN]=\lambda$.
\end{proof}

\section{The inclusion graph and the multiplicities}\label{sec:graph}

We first arrange condition (\ref{cond:index}) of Proposition~\ref{prop:limit}.
The graph will determine the vertical inclusions and their traces.
We then choose horizontal multiplicities for which the conditional
expectations can be made close.

\subsection{Three kinds of bridges}
Fix $\lambda=M+f\geq16$, where $M$ is an integer and $0\leq f<1$.
We shall construct a zero-one matrix $G$ with row set $\cV$
and column set $\cJ$.
We write $a\in j$ if $G_{aj}=1$. A leaf at $a$ is a column with
its only nonzero entry at $a$. Write $\cL_a$ for the leaves at
$a$ and $L_a=|\cL_a|$. Put $T=GG^\tp$.

Shearer \cite{Shearer} varied the number of leaves along a path
to prescribe a limit of graph norms. Schou
\cite[Propositions~19.1 and~19.7]{Schou} used ratios of consecutive
weights to obtain summable Perron--Frobenius vectors.
We also vary the number of vertices on each level. This lets
us change the number of leaves without changing the total
squared mass of a level.

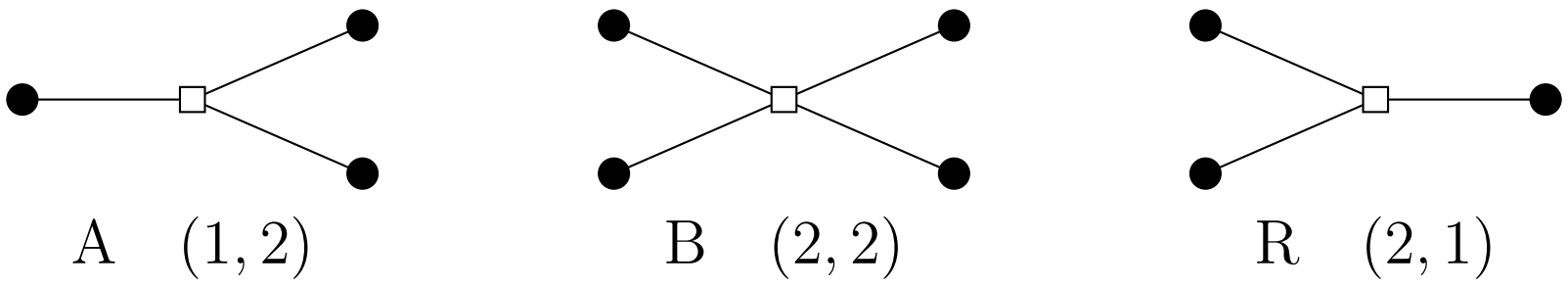
\begin{figure}[ht]
\centering
\begin{tikzpicture}[x=1cm,y=1cm,
 v/.style={circle,fill=black,inner sep=2.2pt},
 b/.style={rectangle,draw,fill=white,inner sep=2.4pt}]
\foreach \x/\name/\l/\r in {0/A/1/2,4/B/2/2,8/R/2/1}{
 \begin{scope}[shift={(\x,0)}]
 \foreach \j in {1,...,\l}
   \draw (-1.15,{(\l+1)/2-\j}) node[v]{} -- (0,0);
 \foreach \j in {1,...,\r}
   \draw (1.15,{(\r+1)/2-\j}) node[v]{} -- (0,0);
 \node[b] at (0,0){};
 \node at (0,-1) {$\mathrm{\name}\quad(\l,\r)$};
 \end{scope}}
\end{tikzpicture}
\caption{The three bridges. The black vertices lie at levels $i$
and $i+1$. The square represents one column of $G$. Leaves are omitted.}
\label{fig:graph}
\end{figure}

At level $i$ take $W_i$ row vertices of the same weight $H_i$,
with $H_0=1$. A link between levels $i$ and $i+1$ consists of
bridges of the same type in Figure~\ref{fig:graph}. Each bridge
contains $p_i$ vertices on the first level and $q_i$ on the second.
Write $H$ for the resulting function on the row vertices.
To choose the number of leaves, observe that
\[
      \frac{(TH)_a}{H(a)}
       = L_a+\sum_{\substack{B\ni a\\ B\text{ a bridge}}}
                       \frac{\sum_{b\in B}H(b)}{H(a)}.
\]
Thus once the bridge sum has fractional part $f$, we can fill
the difference to $\lambda$ with leaves provided the sum is at
most $\lambda$. Put $x_i=\frac{q_i H_{i+1}}{H_i}$. The contribution of
a bridge at the two ends is
\begin{equation}\label{eq:bridge-mass}
 \frac{p_iH_i+q_iH_{i+1}}{H_i}=p_i+x_i,\qquad
 \frac{p_iH_i+q_iH_{i+1}}{H_{i+1}}=q_i+\frac{p_iq_i}{x_i}.
\end{equation}

Ordinarily a link partitions the vertices at each end. Thus
\begin{equation}\label{eq:mass}
 \frac{W_{i+1}}{W_i}=\frac{q_i}{p_i},\qquad
 \frac{H_{i+1}}{H_i}=\frac{x_i}{q_i},\qquad
 \frac{W_{i+1}H_{i+1}^2}{W_iH_i^2}=\frac{x_i^2}{p_iq_i}.
\end{equation}
We also allow two copies of the first link on the same root
vertices with disjoint successors. We call this a double root.
In this case the first and
third ratios in (\ref{eq:mass}) are doubled at $i=0$.

\subsection{Choosing the weights}
For $f=0$ take one root vertex with $M$ leaves and no bridges.
Then $G=(1,\ldots,1)$ and $T=(M)$. Suppose $0<f<1$. We first use only $\mathrm A$ and
$\mathrm B$, so that $q_i=2$. We shall reverse some $\mathrm A$
links afterwards. At the root take
\[
 x_0=1+f\quad\text{for one copy},\qquad
 x_0=1+\frac{f}{2}\quad\text{for two copies}.
\]
These choices give fractional part $f$ at level zero. At an
interior level $i+1$, (\ref{eq:bridge-mass}) requires
$x_{i+1}+\frac{2p_i}{x_i}\in f+\mathbb Z$. If $f-\frac{2p_i}{x_i}$ is an
integer we stop at level $i+1$. Otherwise take
\[
                     x_{i+1}=1+\left\{f-\frac{2p_i}{x_i}\right\},
\]
where $\{u\}$ is the fractional part of $u$. In particular
$1<x_i<2$. We restrict the choice of $\mathrm B$ to
$x_i\geq t$, where
\[
                       a=\frac{2}{1+f},\qquad t=\frac{4}{2+f}.
\]
Since $1<a<t<2$, the possible steps, with $x=x_i$, are
\begin{equation}\label{eq:steps}
\begin{array}{c|c|c}
 \text{step}&\text{range}&x_{i+1}\\ \hline
 \rule{0pt}{1.2em}\text{low }\mathrm A & 1<x<a & L(x)=3+f-\frac{2}{x}\\[3pt]
 \text{high }\mathrm A & a<x<2 & J_1(x)=2+f-\frac{2}{x}\\[3pt]
 \text{high }\mathrm B & t<x<2 & J_2(x)=3+f-\frac{4}{x} .
\end{array}
\end{equation}
At $x=a$ we take a terminal $\mathrm A$. At $x=t$ we may take
a terminal $\mathrm B$ or continue with $\mathrm A$. Count the
terminal step as high.

The derivative of each branch in (\ref{eq:steps}) is $\frac{2p_i}{x_i^2}$.
By (\ref{eq:mass}) growth of the derivatives gives decay of the
squared masses. We use the following choice of branches.
Let $m$ be the least nonnegative integer with $L^m(1+f)\geq a$.
It exists since $x(L(x)-x)=x(3+f-x)-2>0$ on $[1,2]$.

\begin{lemma}\label{lem:choice}
One can choose the root and the steps in (\ref{eq:steps}) so that
\begin{equation}\label{eq:summable}
                 \sum_j\prod_{i<j}\frac{x_i^2}{2p_i}<\infty ,
\end{equation}
where $j$ runs over the levels. Each high step is preceded by
$m$ or $m+1$ low steps since the previous high step or the start.
The next high step after a $\mathrm B$, if present, is $\mathrm A$.
If $f\geq\frac{3}{5}$ and a low $\mathrm A$ at $x$ is followed by a high
$\mathrm A$, then
\[
                              L(x)<1+2(1-f).
\]
\end{lemma}

We prove this lemma in Appendix~\ref{app:returns}. The last
estimate is used in Lemma~\ref{lem:saturated} to control the
number of labels. We now use the restriction on successive
high steps to ensure that there are enough vertices on every
level.

\subsection{Reversing a string of links}
A low $\mathrm A$ followed by $\mathrm B$ would contribute
$2+\frac{2}{x}+2+L(x)=7+f$ at their common level. This would leave only
$M-7$ leaves. We reduce this contribution by one as follows.

Reverse the entire run of low steps immediately preceding
each $\mathrm B$, changing them from $\mathrm A$ to $\mathrm R$.
Keep $x_i$ fixed and recompute the weights
using $H_{i+1}=\frac{x_iH_i}{q_i}$ with the new $q_i$.
Since $p_iq_i=2$ for both types, (\ref{eq:mass}) gives the same
squared mass ratio. By (\ref{eq:bridge-mass}) the contribution
increases by one on the left and decreases by one on the right.
The changes therefore cancel at every interior level of the string.
If the string starts at a double root, both initial bridges are
reversed, giving an increase of two at each root vertex.

\begin{lemma}\label{lem:graph}
The above links can be realized with finitely many vertices at
each level. The resulting
incidence matrix $G$ with suitable leaves admits a strictly positive
unit vector $h\in\ell^2(\cV)$, constant on each level, such that
\begin{equation}\label{eq:leaves}
 Th=\lambda h,\qquad \|T\|=\lambda,\qquad
 M-6\leq L_a\leq M,\qquad 2\min_a L_a>\lambda .
\end{equation}
On any finite collection of initial levels a finite group of graph
automorphisms preserving levels acts transitively on each level.
\end{lemma}
\begin{proof}
For integral $\lambda$ take $h=1$ at the single vertex and the
trivial group. Suppose $0<f<1$. Take $W_0=2^{m+2}$ and index the root
vertices by binary strings of length $m+2$. For $\mathrm A$ join a
string to its two extensions. For $\mathrm R$ join the two strings
differing in their last bit to their common prefix. For $\mathrm B$
join such a pair to the same pair at the next level. In the double
case keep a separate bit at all positive levels to distinguish
the two copies. The preceding rules apply only to the ordinary
string.

An initial string of reversals deletes at most $m+1$ bits. After
a $\mathrm B$, the next high step is $\mathrm A$ and the low steps
before it are unreversed. Together they add at least $m+1$ bits
before another string of reversals can begin. Thus at least one
ordinary bit is always present. Flipping a given bit wherever it
occurs preserves all links. The copy bit may also be flipped.
The flips needed on finitely many levels generate a finite group
transitive on each of these levels.

For the total contribution of the bridges at an interior vertex,
write $x,y$ for the incoming and outgoing parameters. Its value is
\[
              q_{\rm in}+\frac{p_{\rm in}q_{\rm in}}x+p_{\rm out}+y .
\]
The only possibilities follow from Lemma~\ref{lem:choice} and the
reversal rule. Substituting (\ref{eq:steps}) gives
\begin{equation}\label{eq:meetings}
\begin{array}{c|cccccc}
 \text{successive links}&\mathrm{AA}&\mathrm{AB}&\mathrm{BA}&
              \mathrm{AR}&\mathrm{RR}&\mathrm{RB}\\ \hline
 \text{contribution minus }f&5\text{ or }6&6&6&6&6&6 .
\end{array}
\end{equation}
In particular, after reversal the contribution at $\mathrm{RB}$
is $1+\frac{2}{x}+2+L(x)=6+f$. At $\mathrm{AA}$ it is $5+f$ for a high
incoming step and $6+f$ for a low one.

A single root link contributes $p_0+1+f$ and a double link
$2p_0+2+f$. At a terminal level the incoming contribution is
less than five since $x>1$ and $x\geq t>\frac{4}{3}$ on $\mathrm B$.
In all cases the difference between $\lambda$ and the contribution
is an integer in $[M-6,M]$. Take this difference as $L_a$.
The vertex permutations extend to the leaves by preserving their
local numbering.

For $j\geq1$, iterating (\ref{eq:mass}) gives
\[
 W_j H_j^2
 = W_0\prod_{i<j}\frac{x_i^2}{p_iq_i}\,
 \begin{cases}
 1&\text{at an ordinary root},\\
 2&\text{at a double root}.
 \end{cases}
\]
After reversal $p_iq_i$ is still the denominator $2p_i$
of (\ref{eq:summable}) evaluated before reversal. Hence
$\sum_i W_iH_i^2<\infty$. Normalize the weights to get $h$.
Then $Th=\lambda h$ by construction. Since $M\geq16$,
$2(M-6)>M+f$. All degrees are bounded, so $T$ is bounded. For finitely supported $g$ we have
\[
 \lambda\|g\|_2^2-\langle Tg,g\rangle
 =\frac{1}{2}\sum_{a,b}T_{ab}h_ah_b
             \left|\frac{g_a}{h_a}-\frac{g_b}{h_b}\right|^2 .
\]
Since $T\geq0$, this proves $\|T\|=\lambda$.
\end{proof}

\subsection{The finite-dimensional inclusions}
We now fix the graph. The vector $h$ determines the trace at
every finite stage. In fact,
putting $w=G^\tp h$, we have
\[
 w_i=\sum_{a\in i}h_a,\qquad \sum_{i\ni a}w_i=\lambda h_a .
\]
Let $x=(x_a)_{a\in\cV}$ be a nonzero finitely supported vector
of nonnegative integers recording the block sizes. Put
$E_a=\bC^{x_a}$, $F_i=\bigoplus_{a\in i}E_a$ and
$Z_x=\sum_a x_ah_a$. Consider the inclusion
\begin{equation}\label{eq:finite}
 \cA(x)=\bigoplus_{a\in\cV}\cB(E_a)
 \ \subset\
 \cB(x)=\bigoplus_{i\in\cJ}\cB(F_i),\qquad
 (z_a)_a\longmapsto\left(\bigoplus_{a\in i}z_a\right)_i .
\end{equation}
Here $\cB(E)$ denotes the algebra of all operators on $E$ and zero
summands are omitted. The traces of minimal projections in these
blocks are, respectively,
\[
           \alpha_a=\frac{h_a}{Z_x},\qquad
           \beta_i=\frac{w_i}{\lambda Z_x}.
\]
Indeed, $\sum_a x_a\alpha_a=1$ and
$\sum_{i\ni a}\beta_i=\alpha_a$.
For $z=(z_i)_i\in\cB(x)$, write $z^i_{aa'}$ for the block from
$E_{a'}$ to $E_a$. For $y\in\cA(x)$ we have
\[
 \sum_a\alpha_a\Tr\big(y_a(\bE_{\cA(x)}z)_a\big)
 =\tau(yz)=\sum_a\sum_{i\ni a}\beta_i\Tr(y_a z^i_{aa}).
\]
It follows that
\begin{equation}\label{eq:exp}
 (\bE_{\cA(x)}z)_a=\sum_{i\ni a}\pi_{ai}z^i_{aa},
 \qquad \pi_{ai}=\frac{\beta_i}{\alpha_a}=\frac{w_i}{\lambda h_a}.
\end{equation}
The numbers $\pi_{ai}$ depend only on the graph. We use them
on all edges, including those with $x_a=0$.
Since each $E_a$ occurs at most once in $F_i$, we have
\[
 \cA(x)'\cap\cB(x)
 =\left\{\left(\bigoplus_{a\in i} f(a,i)I_{E_a}\right)_i
      \ \middle|\ f\in\ell^\infty(\Omega(x))\right\},
 \qquad \Omega(x)=\{(a,i)\mid x_a>0,\ a\in i\}.
\]

Since $G$ has entries zero or one, the reciprocal of the optimal
Pimsner--Popa constant for (\ref{eq:finite}) is, by
\cite[Theorem~6.1]{PP},
\[
 \max_{i:F_i\ne0}\sum_{\substack{a\in i\\ x_a>0}}\frac{\alpha_a}{\beta_i}
 =\lambda\max_{i:F_i\ne0}\frac{\sum_{a\in i,\,x_a>0}h_a}{w_i}
 =\lambda .
\]
Indeed, the ratio is at most one and equals one on every nonzero
leaf block. We give the direct estimate and use one such block at
each vertex to obtain a projection with scalar expectation.

\begin{lemma}\label{lem:pp}
Every inclusion (\ref{eq:finite}) satisfies condition \textup{(\ref{cond:index})} of
Proposition~\ref{prop:limit}.
\end{lemma}
\begin{proof}
Fix $i$ with $F_i\ne0$ and sum over $a\in i$ with $x_a>0$.
For $z\in\cB(x)_+$ and $\xi=\bigoplus_{a\in i}\xi_a\in F_i$,
Cauchy--Schwarz and (\ref{eq:exp}) give
\begin{align*}
 \langle z_i\xi,\xi\rangle
 &=\left\|\sum_{a\in i}z_i^{\frac{1}{2}}\xi_a\right\|^2\\
 &\leq\left(\sum_{a\in i}\pi_{ai}^{-1}\right)
\sum_{a\in i}\pi_{ai}\langle z^i_{aa}\xi_a,\xi_a\rangle\\
 &\leq\lambda\sum_{a\in i}\langle(\bE_{\cA(x)}z)_a\xi_a,\xi_a\rangle .
\end{align*}
This proves the inequality on every block $F_i$.
For each $a$ with $x_a>0$ choose a leaf
$c(a)\in\cL_a$. Take $p$ to be the sum of the units of these leaf
blocks. By (\ref{eq:exp}),
\[
 (\bE_{\cA(x)}p)_a=\pi_{a,c(a)}I_{E_a}
     =\frac{h_a}{\lambda h_a}I_{E_a}=\lambda^{-1}I_{E_a}.
 \qedhere
\]
\end{proof}

\subsection{Horizontal multiplicities}
It remains to arrange conditions (\ref{cond:mix}) and (\ref{cond:error}) of
Proposition~\ref{prop:limit}. We use a matrix $X$ between the row
vertices and a matrix $Y$ between the columns. The identity
$GY=XG$ makes the horizontal embeddings compatible. We also
impose $YG^\tp=G^\tp X$ so that the rearranged matrices in
(\ref{eq:V}) are square. Together the identities give
$XT=GYG^\tp=TX$.

Let $F$ be the union of the vertex sets of finitely many initial
levels, including level zero.
Write $\cD_F$ for the bridges meeting $F$. Choose a finite group
$\Gamma$ as in Lemma~\ref{lem:graph}, including all flips through
the endpoints of $\cD_F$ and one further level if present.
Write $D_\Gamma$ for the sum of its permutation matrices on $\cV$.
For positive integers $r,s$ put
\begin{equation}\label{eq:X}
 X=sD_\Gamma T^r,\qquad \Lambda=s|\Gamma|\lambda^r,\qquad
 Y^0=sG^\tp D_\Gamma T^{r-1}G .
\end{equation}
The matrices $X,Y^0$ have nonnegative integral entries and finite
row and column supports. Since $D_\Gamma=D_\Gamma^\tp$ commutes with
$T$ and $D_\Gamma h=|\Gamma|h$,
\[
 X=X^\tp,\quad Xh=\Lambda h,\quad
 GY^0=XG,\quad Y^0G^\tp=G^\tp X .
\]

Let $Q$ project onto the vectors constant on each level.
For a vector $g$ with value $g_i$ on level $i$, and $a$ on
that level, we have
\[
 (Tg)_a=L_a g_i+
 \big(p_{i-1}g_{i-1}+q_{i-1}g_i\big)
 +\big(p_i g_i+q_i g_{i+1}\big).
\]
Omit a term for a missing link and double the last parenthesis
at a double root. Since $L_a$ is constant on the level, this
space is invariant under $T$ and hence reduces $T=T^*$.
The equation $Tg=\lambda g$ determines $g_{i+1}$ from $g_i$
and $g_{i-1}$ whenever a next level exists. Thus $g_0$ determines
$g$, so the eigenvalue $\lambda$ is simple on this space.
As in \cite[Proposition~17.1]{Schou},
the spectral theorem for $0\leq \frac{T}{\lambda}\leq I$ therefore gives
\[
                  \left(\frac{T}{\lambda}\right)^r Q \longrightarrow hh^*
                     \quad\text{strongly}.
\]
Only simplicity on the level-constant subspace is needed, even
when the graph is disconnected. For $a$ on a level covered by
the flips, $\frac{D_\Gamma e_a}{|\Gamma|}=Qe_a$. Thus
\begin{equation}\label{eq:asym}
 \frac{X_{ab}}{\Lambda}
 =\left\langle \left(\frac{T}{\lambda}\right)^r Qe_a,e_b\right\rangle\longrightarrow h_a h_b,
 \qquad
 \frac{(XT)_{ab}}{\Lambda}\longrightarrow\lambda h_a h_b,\qquad
 \frac{(XT)_{ab}}{X_{ab}}\longrightarrow\lambda .
\end{equation}
These limits are uniform on the prescribed finite set and
independent of $s$. The entries are constant within each of
these levels in either variable.

Fix $a\in F$ and read $(X_{ab})_{b\in B}$ along a bridge $B\in\cD_F$
of parameter $x$. Write $n$ for the larger dimension and $k$
for the smaller. By (\ref{eq:mass}) and (\ref{eq:asym}),
\begin{equation}\label{eq:sizes}
\begin{array}{c|ccc}
 &\mathrm A&\mathrm R&\mathrm B\\ \hline
 \text{dimensions}& n,k,k&k,k,n& n,n,k,k\\[3pt]
 \lim \frac{k}{n}& \frac{x}{2}&\frac{1}{x}&\frac{x}{2}
\end{array}
\end{equation}
Thus $k<n<2k$ and on $\mathrm B$ we even have $n<\frac{3k}{2}$
for large $r$, since $x\geq\frac{4}{2+f}>\frac{4}{3}$ there.
The same statements hold in the other variable.

To separate the two unitarity conditions we want
$Y_{CB}=0$ for $C,B\in\cD_F$. Each bridge column of $G$ is the
sum of one leaf column at each of its vertices. We can therefore
redistribute a bridge multiplicity among the leaves without
changing the path counts.

\begin{lemma}\label{lem:Y}
For all sufficiently large $r$ and all sufficiently divisible $s$,
there is a nonnegative integral matrix $Y$ with finite row and column
supports satisfying
\begin{equation}\label{eq:paths}
 GY=XG,\qquad YG^\tp=G^\tp X,\qquad Yw=\Lambda w .
\end{equation}
We have $Y_{CB}=0$ for $C,B\in\cD_F$. For $a,b\in F$,
$c\in\cL_a$ and $j\in\cL_b$, with $C,B$ ranging over $\cD_F$
where applicable, we have
\begin{equation}\label{eq:Ylocal}
 \begin{aligned}
 Y_{cB}&=\frac{\sum_{b'\in B}X_{ab'}}{L_a},&
 Y_{Cj}&=\frac{\sum_{a'\in C}X_{a'b}}{L_b},\\
 Y_{cj}&=\frac{(L_a+L_b)X_{ab}-(XT)_{ab}}{L_a L_b}.
 \end{aligned}
\end{equation}
\end{lemma}

\begin{proof}
For each bridge $C$ let
\[
 r_C=e_C-\sum_{a\in C}\frac{1}{L_a}\sum_{c\in\cL_a}e_c
       \ \in\ell^2(\cJ).
\]
Since $Ge_c=e_a$ for $c\in\cL_a$ and $Ge_C=\sum_{a\in C}e_a$,
we have $Gr_C=0$. Put
\[
 Y=Y^0-\sum_{C,B\in\cD_F}Y^0_{CB}\,r_C r_B^\tp .
\]
Then $GY=GY^0$, $YG^\tp=Y^0G^\tp$, and
$Yw=YG^\tp h=G^\tp Xh=\Lambda w$. The correction sets
$Y_{CB}=0$ for $C,B\in\cD_F$ and leaves the other bridge-to-bridge
entries unchanged. It can only increase entries with exactly one
leaf index.

Since $D_\Gamma T=TD_\Gamma$, $Y^0$ is symmetric and so is $Y$. The leaves at a
given vertex have identical columns in $G$, hence identical rows
and columns in $Y^0$ and in $Y$. For $c\in\cL_a$, $j\in\cL_b$,
the $(a,B)$ entry of $GY=XG$ and the $(c,b)$ entry of
$YG^\tp=G^\tp X$ give
\begin{align*}
 L_aY_{cB}&=\sum_{b'\in B}X_{ab'}-\sum_{C\ni a}Y_{CB},\\
 L_bY_{cj}&=X_{ab}-\sum_{B\ni b}Y_{cB}.
\end{align*}
Here $B,C$ range over bridges. Using
\[
 (XT)_{ab}=L_bX_{ab}+\sum_{B\ni b}\sum_{b'\in B}X_{ab'},
\]
we obtain
\[
 L_aL_bY_{cj}=(L_a+L_b)X_{ab}-(XT)_{ab}
                    +\sum_{C\ni a,\,B\ni b}Y_{CB}.
\]
For $a,b\in F$ the bridge terms vanish, giving (\ref{eq:Ylocal})
by symmetry.

Only entries with two leaf indices can decrease. For every
affected pair, $a$ and $b$ lie in the finite union of the bridges
in $\cD_F$, including their endpoints outside $F$. Our choice of
$\Gamma$ therefore allows us to apply (\ref{eq:asym}) at both
vertices. By (\ref{eq:leaves}),
\[
 \frac{(L_a+L_b)X_{ab}-(XT)_{ab}}{\Lambda}
 \longrightarrow (L_a+L_b-\lambda)h_ah_b>0 .
\]
The remaining bridge sum is nonnegative, so $Y$ is nonnegative
for large $r$. Taking $s$ divisible by
the square of a common multiple of the possible $L_a$ clears all
denominators in the correction.
\end{proof}

\section{An array of projections}\label{sec:lin}

\subsection{The finite-dimensional problem}
Fix $F$ and take $r,s$ as in Lemma~\ref{lem:Y}. By (\ref{eq:asym})
we can take $r$ large enough that $X_{ab}>0$ for all $a,b$ in
$F\cup\bigcup_{B\in\cD_F}B$. For a square of vertices, the two
path identities in (\ref{eq:paths}) read
\[
 \begin{array}{ccc}
 i & \xrightarrow{\;\;Y_{ij}\;\;} & j\\
 \big\uparrow && \big\uparrow\\
 a & \xrightarrow{\;\;X_{ab}\;\;} & b
 \end{array}
 \qquad
 \begin{aligned}
 \sum_{i\ni a} Y_{ij}&=\sum_{b\in j}X_{ab} &&\text{for fixed }a,j,\\
 \sum_{j\ni b} Y_{ij}&=\sum_{a\in i}X_{ab} &&\text{for fixed }b,i .
 \end{aligned}
\]
Put $\cH_{ab}=\bC^{X_{ab}}$ and $\cK_{ij}=\bC^{Y_{ij}}$.
The first identity allows us to choose unitaries
\begin{equation}\label{eq:U}
 U^{aj}=[U^{aj}_{b,i}]_{b\in j,\,i\ni a}
 \colon\bigoplus_{i\ni a}\cK_{ij}\longrightarrow
                     \bigoplus_{b\in j}\cH_{ab}.
\end{equation}
For the other two corners $b,i$, we rearrange the same blocks using
the trace weights in the biunitary condition
\cite[Theorem~1.10(b)]{Schou}. Set
\begin{equation}\label{eq:V}
 V^{bi}=\left[\sqrt{\frac{\pi_{bj}}{\pi_{ai}}}\,U^{aj}_{b,i}
       \right]_{a\in i,\,j\ni b}
 \colon\bigoplus_{j\ni b}\cK_{ij}\longrightarrow
                    \bigoplus_{a\in i}\cH_{ab}.
\end{equation}
Here $\frac{\pi_{bj}}{\pi_{ai}}=\frac{h_aw_j}{h_bw_i}$, and the second path
identity makes $V^{bi}$ square. The biunitary condition requires
both families to be unitary. We keep $U^{aj}$ unitary and allow
$V^{bi}(V^{bi})^*-I$ to tend to zero on a prescribed finite set.
Formula (\ref{eq:coefficient}) relates this defect to the error in
the commuting square condition.

Since $Y_{CB}=0$ for $C,B\in\cD_F$, only leaf inputs occur in
$U^{aB}$ and $V^{bC}$ for $a,b\in F$ and $B,C\in\cD_F$. For $a\in F$ and
$B\in\cD_F$, we seek isometries
$W_{cB}^{ab}\colon\cK_{cB}\to\cH_{ab}$ such that
\begin{equation}\label{eq:first}
 \left[\left(\frac{X_{ab}}{\sum_{b'\in B}X_{ab'}}\right)^{\frac{1}{2}}
 W_{cB}^{ab}\right]_{b\in B,\,c\in\cL_a}
 \colon\bigoplus_{c\in\cL_a}\cK_{cB}
          \longrightarrow\bigoplus_{b\in B}\cH_{ab}
 \quad\text{is unitary}.
\end{equation}
In the reverse direction, if $b\in F$, $C\in\cD_F$ and
$j\in\cL_b$, the factor in (\ref{eq:V}) is $\sqrt{\frac{h_a}{w_C}}$.
By (\ref{eq:asym}),
\[
 \frac{X_{ab}}{\sum_{a'\in C}X_{a'b}}\longrightarrow
 \frac{h_a}{\sum_{a'\in C}h_{a'}}=\frac{h_a}{w_C}.
\]
This leads us to seek isometries
$W_{Cj}^{ab}\colon\cK_{Cj}\to\cH_{ab}$ such that
\begin{equation}\label{eq:second}
 \left[\left(\frac{X_{ab}}{\sum_{a'\in C}X_{a'b}}\right)^{\frac{1}{2}}
 W_{Cj}^{ab}\right]_{a\in C,\,j\in\cL_b}
 \colon\bigoplus_{j\in\cL_b}\cK_{Cj}
          \longrightarrow\bigoplus_{a\in C}\cH_{ab}
 \quad\text{is unitary}.
\end{equation}
Each construction uses all vertices of its bridge, including
those outside $F$. The two constructions have no common blocks.

For a star with one infinite arm, Stojanovic
\cite[Proposition~2.5]{Stojanovic} reduced the commuting square
condition to finding a unitary whose nonzero blocks are
prescribed scalar multiples of unitaries. In
(\ref{eq:first}) and (\ref{eq:second}) the isometries can be
rectangular, and we must also arrange their ranges.

For two leaves $c\in\cL_a$, $j\in\cL_b$, the factor in (\ref{eq:V})
is exactly one. Thus the same isometry $\cK_{cj}\to\cH_{ab}$ must
fit into both block rows. Write $M^{ab}_{cj}$ for its range projection
and put
\[
 A^{ab}_{cB}=W^{ab}_{cB}(W^{ab}_{cB})^*,\qquad
 D^{ab}_{Cj}=W^{ab}_{Cj}(W^{ab}_{Cj})^* .
\]
For $a,b\in F$ we seek $\operatorname{rank}M^{ab}_{cj}=Y_{cj}$ and
\begin{equation}\label{eq:fill}
 \sum_{j\in\cL_b}M^{ab}_{cj}+\sum_{B\ni b}A^{ab}_{cB}=I,\qquad
 \sum_{c\in\cL_a}M^{ab}_{cj}+\sum_{C\ni a}D^{ab}_{Cj}=I .
\end{equation}
Sums over $B,C$ run only over bridges. The second identity makes
$U^{aj}$ unitary for a leaf $j$. The first does the same for
$V^{bc}$ up to the scalar factors on bridge blocks, which tend to
one. Indeed, if projections sum to $I$, then compressing to the
range of any one of them shows that the ranges are orthogonal.
This orthogonality is required separately in each row and in
each column. Entries in different rows and different columns
need not commute.

\begin{proposition}\label{prop:array}
For every $F$ as above and all sufficiently large $r$ there is a
positive integer $s$ as in Lemma~\ref{lem:Y} such that one can
choose the isometries in \textup{(\ref{eq:first})} and
\textup{(\ref{eq:second})} and projections $M^{ab}_{cj}$ of
rank $Y_{cj}$ satisfying \textup{(\ref{eq:fill})} for all
$a,b\in F$. The same choices must work simultaneously for all
bridges meeting $F$, with every output of each bridge included.
\end{proposition}

We first allow the dimensions of the input blocks and the ranks
of $M^{ab}_{cj}$ to vary with the leaf labels. We solve the two
equations in (\ref{eq:fill}) locally, then make the local choices
compatible in Sections~\ref{sec:names} and~\ref{sec:bases}.
A direct sum over cyclic shifts of the labels will give the
prescribed ranks at the end of Section~\ref{sec:bases}.

\subsection{Two consecutive coordinates}
For the scalar construction put $X=D_\Gamma T^r$, taking $s=1$
in (\ref{eq:X}).
Only the dimensions $X_{ab}$ are needed at this point. The
multiplicities in (\ref{eq:Ylocal}) will be integral after the
final averaging.
In $\cH_{ab}$, $a,b\in F$, we call a scalar coordinate a
\emph{site} and the boundary between sites $v,v+1$ a \emph{cut}.
A label is a leaf index. Within each bridge, columns with the
same label form one input block. After normalization the
components of these columns in each output must be orthonormal.

We shall construct scalar unitaries for (\ref{eq:first}) and
(\ref{eq:second}) in Lemma~\ref{lem:unitary}. Each column has
squared norm $\frac{d}{N}$ in an output of dimension $d$, where $N$ is
the sum of the output dimensions. After normalization, each
bridge gives vectors supported on one site, called singletons,
and, up to a common phase, one pair
\begin{equation}\label{eq:pair}
          \sqrt{x}\,e_v\ \pm\ \zeta\sqrt{1-x}\,e_{v+1},
          \qquad 0<x<1,\quad |\zeta|=1
\end{equation}
at each cut. For each bridge and output separately we can take
$\zeta=1$ at all cuts. Indeed, fix the phase at the first site
and choose the next phase successively so that the ratio of the
phases at $v+1$ and $v$ is $\overline\zeta$.

The bridges at $b$ give the row family in (\ref{eq:first}),
with labels in $\cL_a$. Those at $a$ give the column family in
(\ref{eq:second}), with labels in $\cL_b$. Each family has one
or two bridges when $f>0$. If $f=0$, both families are empty
and one can pass directly to the last step of the proof of
Proposition~\ref{prop:array}.

In each family the projections on the normalized vectors sum to
$\rho I$. Indeed, the block row of a unitary times its adjoint
is the identity, and normalization multiplies this by $\frac{N}{d}$.
Since $XT=TX$, the two values are
\begin{equation}\label{eq:rho}
 \begin{aligned}
 \rho_{\rm row}
  &=\sum_{B\ni b}\frac{\sum_{b'\in B}X_{ab'}}{X_{ab}}
     =\frac{(XT)_{ab}}{X_{ab}}-L_b,\\
 \rho_{\rm col}
  &=\sum_{C\ni a}\frac{\sum_{a'\in C}X_{a'b}}{X_{ab}}
     =\frac{(XT)_{ab}}{X_{ab}}-L_a .
 \end{aligned}
\end{equation}
By (\ref{eq:leaves}) and (\ref{eq:asym}) both are at most
$6+f+o(1)<7$ for large $r$.

At cut $v$ let $s_v$ be the sum of the left weights $x$ in
(\ref{eq:pair}), counting each pair once. Compress the sum of
the projections to the first $v$ sites and take the trace.
Each vector supported there contributes one, each vector
supported beyond the cut contributes zero, and a pair crossing
the cut contributes $2x$. Thus $v\rho-2s_v\in\mathbb Z$. Since
$\rho_{\rm row}-\rho_{\rm col}=L_a-L_b$, we obtain
\begin{equation}\label{eq:half}
               2(s_v^{\rm row}-s_v^{\rm col})\in\mathbb Z .
\end{equation}
This leaves just two possibilities for the fractional parts.
To see why only the fractional part matters, we first group the
vectors of a fixed sign in one family. This is an elementary
case of the diagonal problem in \cite{Horn}. Since there are at
most two weights, we can write down the basis.

\begin{lemma}\label{lem:plane}
Let $x_1,\ldots,x_l\in(0,1)$ with $l=1$ or $2$ and let
$\theta$ be the fractional part of their sum. On $\bR^2$
let $Je_0=e_1$, $Je_1=-e_0$. There are real unit vectors
$a_i,b_i\in\bR^2$ such that for each $\sigma=\pm1$ and
$t=0,1$ the vectors
\begin{equation}\label{eq:plane}
       (\sqrt{x_i}\,J^ta_i,\ \sigma\sqrt{1-x_i}\,J^tb_i),
       \qquad 1\leq i\leq l,
\end{equation}
are orthonormal. Their span is generated by coordinate axes
and, if $\theta>0$, the line through
\begin{equation}\label{eq:line}
             (\sqrt{\theta}\,e_t,\ \sigma\sqrt{1-\theta}\,e_t).
\end{equation}
For an end of total weight $w$ the axes used, including the
component of this line, are $e_t$ if $w\leq1$ and both axes
if $w>1$.
\end{lemma}
\begin{proof}
It suffices to take $\sigma=1$ and $t=0$.
For one weight take $a_1=b_1=e_0$. For two weights put
$u=x_1+x_2$. If $u\leq1$, set
\[
 \xi=(\sqrt u\,e_0,\sqrt{1-u}\,e_0),\qquad
 \eta=(0,e_1).
\]
When $u=1$ take $\eta=(0,e_0)$ instead. Use the two vectors
\[
 \sqrt{\frac{x_1}{u}}\,\xi+\sqrt{\frac{x_2}{u}}\,\eta,\qquad
 \sqrt{\frac{x_2}{u}}\,\xi-\sqrt{\frac{x_1}{u}}\,\eta .
\]
They are orthonormal and have left squared norms $x_1,x_2$.
If $u>1$, apply the same formula to $1-x_1,1-x_2$ and interchange
the two ends. The left weight of the resulting line is
$1-(2-u)=u-1$. Applying $J^t\oplus\sigma J^t$ proves the lemma.
\end{proof}

\subsection{Why ten labels suffice}
We call an end of weight $w$ short if $w\leq1$ and long
otherwise. We refer to $t$ as a bit, with values zero and one.
For each sign and bit reserve the axes of Lemma~\ref{lem:plane}
for its label. On the physical axis $e_z$ the two signs of bit
$z$ occur, and at a long end the two signs of bit $1-z$ also
occur. Hence the number of labels reserved per coordinate is
$2\lceil w\rceil$. A short end has the useful property
that the change $e_t\mapsto J^ta_i$ or $e_t\mapsto J^tb_i$
there is diagonal.

If the two fractional parts agree and are positive, we can
identify the lines in (\ref{eq:line}) and use their common
perpendicular in both equations in (\ref{eq:fill}). If both
parts vanish, all the reserved axes are already full. If the two parts differ, write
them as $p+\frac{1}{2}$ and $p$ by (\ref{eq:half}). For $0<p<\frac{1}{2}$
we shall need an extra coordinate on the left in the first
family and on the right in the second. If $p=0$, we use one
extra coordinate at each end in the family of integral sum.
We call an end supplying an extra coordinate a donor end.

\begin{lemma}\label{lem:cost}
Let $c(w)$ equal $2\lceil w\rceil+1$ at a donor end and
$2\lceil w\rceil$ otherwise.
At every site in either family the number of labels needed,
including one per singleton, is at most ten.
\end{lemma}
\begin{proof}
At a site with $q$ singletons, take the diagonal entry in
(\ref{eq:rho}). With $w$ the weight at this site from an adjacent
cut, we get
\begin{equation}\label{eq:count}
              q+2\sum w=\rho<7 .
\end{equation}
In particular, for the preceding cut $w$ is the sum of the
\emph{right} weights. If the fractional parts agree,
$c(w)-2w<2$. Otherwise for $p>0$ we have
\[
\begin{array}{c|cc|cc}
 &\multicolumn{2}{c|}{\text{left end}}&
             \multicolumn{2}{c}{\text{right end}}\\
 &\{w\}&c(w)-2w&\{w\}&c(w)-2w\\ \hline
 \rule{0pt}{1.2em}\text{first family}&p+\frac{1}{2}&2-2p&\frac{1}{2}-p&1+2p\\[3pt]
 \text{second family}&p&2-2p&1-p&1+2p
\end{array}
\]
For $p=0$ the integral list consists of two weights of sum one.
All four differences are then one. As a site meets at most two
cuts, the integer $q+\sum c(w)$ is less than $7+2+2=11$.
\end{proof}

\subsection{A common projection at a cut}
Suppose the two fractional parts are $\theta=p+\frac{1}{2}$ and $p$,
with $0<p<\frac{1}{2}$. For a fractional part $u$, the perpendiculars to
the two occupied lines in (\ref{eq:line}) are generated by
$(\sqrt{1-u},\pm\sqrt u)$. Their projections sum to
$\bigl(\begin{smallmatrix}2(1-u)&0\\0&2u\end{smallmatrix}\bigr)$.
In particular,
\begin{equation}\label{eq:local-balance}
 2\begin{pmatrix}1-\theta&0\\0&\theta\end{pmatrix}
   +\begin{pmatrix}1&0\\0&0\end{pmatrix}
 =
 2\begin{pmatrix}1-p&0\\0&p\end{pmatrix}
   +\begin{pmatrix}0&0\\0&1\end{pmatrix}.
\end{equation}
This explains the choice of the two donor ends. To obtain the
individual entries of the array we work with two copies of
each coordinate.

Write $H=\bC^2$ with the quarter turn $J$ of Lemma~\ref{lem:plane}.
In each family give the positive perpendicular two labels, one
on each $e_i$, and give the negative perpendicular one label on
all of $H$. The extra axis for the label of $e_i$ is $Je_i$ at
its donor end. We shall rotate just these ends. The idea is to
put $(e_i,e_i)$ in both spaces with index $i$. Comparing its two
components prescribes the cosines $\sqrt{\frac{1-\theta}{\theta}}$
and $\sqrt{\frac{p}{1-p}}$.

\begin{lemma}\label{lem:two-plane}
On the left in the first family and on the right in the second
family use the respective rotations
\begin{equation}\label{eq:rotations}
 U_L=\frac{\sqrt{1-\theta}\,I+\sqrt{2p}\,J}{\sqrt\theta},
 \qquad U_R=\frac{\sqrt p\,I+\sqrt{2(1-\theta)}\,J}{\sqrt{1-p}} .
\end{equation}
For $i=0,1$ let $P_i,Q_i$ be the projections on the following
subspaces of $H\oplus H$,
\begin{align*}
 \operatorname{ran}P_i
 &=\operatorname{span}\{(\sqrt{1-\theta}\,U_Le_i,\sqrt\theta\,e_i),
                                          (U_LJe_i,0)\},\\
 \operatorname{ran}Q_i
 &=\operatorname{span}\{(\sqrt{1-p}\,e_i,\sqrt p\,U_Re_i),
                                          (0,U_RJe_i)\}.
\end{align*}
Let $P_*,Q_*$ be the projections on
\begin{align*}
 \operatorname{ran}P_*&=\{(\sqrt{1-\theta}\,U_Lx,-\sqrt\theta\,x)
                                    \mid x\in H\},\\
 \operatorname{ran}Q_*&=\{(\sqrt{1-p}\,x,-\sqrt p\,U_Rx)
                                    \mid x\in H\}.
\end{align*}
There is an array of projections with row sums $P_0,P_1,P_*$
and column sums $Q_0,Q_1,Q_*$.
\end{lemma}
\begin{proof}
Both rotations are unitary since $J^*=-J$, $J^2=-I$ and
$\theta-p=\frac{1}{2}$. Let $Z_i$ be the projection on the line through
$(e_i,e_i)$. We have $Z_i\leq P_i,Q_i$. Indeed,
\begin{align*}
 \sqrt\theta\,(e_i,e_i)
 &=(\sqrt{1-\theta}\,U_Le_i,\sqrt\theta\,e_i)
       -\sqrt{2p}\,(U_LJe_i,0),\\
 \sqrt{1-p}\,(e_i,e_i)
 &=(\sqrt{1-p}\,e_i,\sqrt p\,U_Re_i)
       -\sqrt{2(1-\theta)}\,(0,U_RJe_i).
\end{align*}
Put these two common projections on the diagonal and take
differences in their rows and columns.
\begin{equation}\label{eq:local-array}
\begin{array}{c|ccc}
 &Q_0&Q_1&Q_*\\ \hline
 P_0&Z_0&0&P_0-Z_0\\
 P_1&0&Z_1&P_1-Z_1\\
 P_*&Q_0-Z_0&Q_1-Z_1&0
\end{array}
\end{equation}
It remains to check the last row and column. The two $J$ terms
cancel in
\[
 \sqrt{\theta(1-\theta)}\,U_L+\sqrt{p(1-p)}\,U_R^*
                 =(1-\theta+p)I=\frac{1}{2} I .
\]
Summing the two rank-one projections in each $P_i$ gives
\begin{align*}
 P_0+P_1-Q_*&=
 \begin{pmatrix}
 (1-\theta+p)I&
 \sqrt{\theta(1-\theta)}\,U_L+\sqrt{p(1-p)}\,U_R^*\\
 \sqrt{\theta(1-\theta)}\,U_L^*+\sqrt{p(1-p)}\,U_R&
 (\theta-p)I
 \end{pmatrix}\\
 &=\frac{1}{2}\begin{pmatrix} I&I\\ I&I\end{pmatrix}=Z_0+Z_1 .
\end{align*}
Adding the positive and negative perpendiculars cancels the
off-diagonal blocks in each family. Hence (\ref{eq:local-balance})
gives $P_0+P_1+P_*=Q_0+Q_1+Q_*$, so also
$Q_0+Q_1-P_*=Z_0+Z_1$. This proves both identities.
\end{proof}

The calculation concerns a single cut. We next show how to choose
the labels so that the extra axis really is $Je_i$, and how to
apply (\ref{eq:rotations}) without disturbing neighboring cuts.

\section{Bridge unitaries and their labels}\label{sec:names}
\subsection{One matrix for the three kinds of bridges}
We now construct the scalar unitaries used in Section~\ref{sec:lin}.
The sum and difference of two columns give a pair as in
(\ref{eq:pair}). Casazza, Fickus, Mixon, Wang, and Zhou
\cite[Example~10 and Theorems~12--13]{CFMWZ} use such pairs to
construct tight fusion frames. We need the same two columns to
work at every vertex of a bridge.

We refer to the outputs of dimension $k$ and $n$ as the two
\emph{readings} of the matrix. Outputs of the same dimension use
the same order of rows. A boundary between consecutive rows is
\emph{active} at a
reading if its two columns give a pair on successive sites, and
\emph{collapsed} if they give two singletons at the same site.
A boundary active at both readings is called through. For a pair
of left weight $x$, we call $2x-1$ its deviation.

\begin{lemma}\label{lem:unitary}
For each list of dimensions in (\ref{eq:sizes}) there is a unitary
with the following properties. If $N$ is the sum of the dimensions,
every column has squared norm $\frac{d}{N}$ in each output of dimension $d$.
The normalized components consist of singletons and one pair
\textup{(\ref{eq:pair})} at each cut, up to a common phase for
each pair. The absolute deviations satisfy the following bounds.
\[
\begin{array}{c|cc}
 & n\text{-reading}& k\text{-reading}\\ \hline
 \rule{0pt}{1.2em}\mathrm A,\mathrm R & \frac{1+a}{2}&\frac{1}{2}\\[3pt]
 \mathrm B\ \text{at a through boundary}&\frac{\delta}{1+\delta}&\delta
\end{array}
\]
Here $a=\frac{2k}{n}-1$ for $\mathrm A,\mathrm R$ and
$\delta=\frac{n-k}{k}$ for $\mathrm B$.
\end{lemma}

\begin{proof}
We first construct a real orthogonal matrix. Its initial rows
will prescribe the column norms in one part, so orthogonality
will give the norms in the complementary part. To split a part
into two equal outputs we will pair its rows. Write $D$ for $N$
divided by the number of initial rows.
\[
\begin{array}{c|cccc}
 &N&\text{initial rows}&\text{remaining rows}&D\\ \hline
 \mathrm A,\mathrm R&n+2k& n &2k&2+a\\
 \mathrm B&2n+2k&2k&2n&2+\delta
\end{array}
\]

\smallskip
\noindent\emph{Step 1. The two types of rows.}
Give each initial row its own group of columns. Use the letters
$\mathrm S,\mathrm D$ for groups of length two and three. Set
$E_0=0$ and $E_i=E_{i-1}+D-\ell_i$, where $\ell_i$ is the
length of group $i$. Within its group row $i$ has entries $\sqrt{\frac{w}{D}}$ with weights $w$
given by
\[
 \begin{array}{c|c|c}
 &\ell_i&\text{weights}\\ \hline
 \mathrm S&2&1-E_{i-1},\ 1+E_i\\
 \mathrm D&3&1-E_{i-1},\ 1,\ 1+E_i .
 \end{array}
\]
The sum is $\ell_i+E_i-E_{i-1}=D$. We shall arrange
$|E_i|\leq1$ with final value zero, so that $\sum_i\ell_i=N$.
Complete each row within its group to a real orthogonal matrix.
One $\mathrm D$ or two successive $\mathrm S$ rows give two
complementary rows. Call $\mathrm D$ and $\mathrm{SS}$ blocks.

At each boundary replace the last column of one group and the
first of the next by their normalized sum and difference.
All these pairs of columns are disjoint. In the first part we get
\[
          \frac{\sqrt{1+E_i}\,e_i\ \pm\
                     \sqrt{1-E_i}\,e_{i+1}}{\sqrt{2D}} .
\]
The two exterior columns and the middle column of each $\mathrm D$
have weight one. Thus every column has squared norms $\frac{1}{D}$ and
$1-\frac{1}{D}$ in the two parts.

Pair the complementary rows block by block. In the four-vertex
case also pair the initial rows consecutively. On each pair apply
\[
       (u,v)\longmapsto \frac{(u+\mathrm i v,u-\mathrm i v)}{\sqrt{2}} .
\]
Here $u,v$ are the two real entries in any column. Since
$|u\pm\mathrm i v|^2=u^2+v^2$, collecting the two signs in
separate outputs divides the squared norm equally. In particular
\[
 \begin{array}{c|cc}
 & n\text{-reading}&k\text{-reading}\\ \hline
 \rule{0pt}{1.55em}\mathrm A,\mathrm R&\frac{1}{D}=\frac{n}{N} &\frac{1-\frac{1}{D}}{2}=\frac{k}{N}\\[5pt]
 \mathrm B&\frac{1-\frac{1}{D}}{2}=\frac{n}{N} &\frac{1}{2D}=\frac{k}{N} .
 \end{array}
\] At an active boundary the two original columns
go to different sites. Their squared norms in the complementary
part before the sum and difference are
$1-\frac{1+E_i}{D}$ and $1-\frac{1-E_i}{D}$. Hence the deviations are
\begin{equation}\label{eq:deviation}
 \begin{array}{c|cc}
 &\text{initial rows}&\text{complementary rows}\\ \hline
 \rule{0pt}{1.2em}2x-1&E_i&-\frac{E_i}{D-1}.
 \end{array}
\end{equation}
Boundaries within a site give two singletons. The other boundaries
give exactly one pair at each cut.

\smallskip
\noindent\emph{Step 2. Three vertices.}
There are $k$ blocks. Put $\alpha=\frac{2k-n}{k}$ and take $b_j$ to be
a nearest integer to $j\alpha$, $0\leq j\leq k$.
Take $\mathrm D$ if $b_j-b_{j-1}=1$ and $\mathrm{SS}$ otherwise.
The first $j$ blocks use $2j-b_j$ initial rows, so there are $n$
in all. Since $2a=(1+a)\alpha$,
\begin{equation}\label{eq:block-error}
      E_{2j-b_j}=a(2j-b_j)-b_j=(1+a)(j\alpha-b_j).
\end{equation}
These values have absolute value at most $\frac{1+a}{2}<1$ and end
at zero. Within an $\mathrm{SS}$ block the intermediate value
lies between its endpoint values. The $n$-reading uses every row,
and the $k$-reading uses the blocks. Now (\ref{eq:deviation})
gives the two bounds.

\smallskip
\noindent\emph{Step 3. Four vertices.}
Here $0<\delta<\frac{1}{2}$. For $0\leq j\leq n-k$ let $S_j$ be a nearest
integer to $\frac{j}{\delta}$. Concatenate the groups
\begin{equation}\label{eq:B-order}
             \mathrm D(\mathrm{SS})^{\ell-1}\mathrm D,
       \qquad \ell=S_j-S_{j-1}\geq2 .
\end{equation}
Each group has $2\ell$ initial rows and $\ell+1$ blocks.
Since $S_{n-k}=k$, the two totals are $2k$ and $n$. We have
\[
 \begin{aligned}
 E_{2S_j}&=2(\delta S_j-j),& |E_{2S_j}|&\leq\delta,\\
 E_{2S_{j-1}+i}&=E_{2S_{j-1}}+i\delta-1,
              &1&\leq i<2\ell .
 \end{aligned}
\]
The second line increases from a value at least $-1$ to
$E_{2S_j}+1-\delta\leq1$. Equality in $|E_i|\leq1$ is possible
only at an odd index, which is collapsed in the $k$-reading.
Even then the two columns yield nonzero singletons of equal
modulus, since one of $1\pm E_i$ is two and the other is zero.
The $n$-reading always has absolute deviation at most
$\frac{1}{1+\delta}<1$. The through boundaries are exactly the group
boundaries, where (\ref{eq:deviation}) gives the asserted estimates.
\end{proof}

\begin{example}
Take $k=6$, $n=8$ on a $\mathrm B$ link. Here $\delta=\frac{1}{3}$ and
the two groups in (\ref{eq:B-order}) are both
$\mathrm D\,\mathrm{SS}\,\mathrm{SS}\,\mathrm D$.
The active boundaries, numbered by the preceding row, are
\[
 \begin{array}{c|*{11}{c}}
 k\text{-reading}& &2& &4& &\mathbf{6}& &8& &10&\\
 n\text{-reading}&1& &3& &5&\mathbf{6}&7& &9& &11 .
 \end{array}
\]
Only boundary $6$ is through. For instance, the two columns at
boundary $2$ give a pair on sites $1,2$ in the $k$-reading and
two singletons at site $2$ in the $n$-reading.
\end{example}

For later use we count the singletons at an interior site.
In the complementary rows a block $\mathrm D$ has one middle
column and $\mathrm{SS}$ has one collapsed pair. In the initial
rows of $\mathrm B$ there is a collapsed pair at every site and
at most one middle column, since the two $\mathrm D$ rows in
(\ref{eq:B-order}) are in different row pairs. Thus
\[
\begin{array}{c|cccccc}
 \text{links}&\mathrm{AA}&\mathrm{AB}&\mathrm{AR}&\mathrm{RR}&
                       \mathrm{RB}&\mathrm{BA}\\ \hline
 \text{readings}& k,n& k,n&k,k&n,k&n,n&k,n\\
 \text{maximum number }q&3&4&4&3&3&4 .
\end{array}
\]
At double roots of types $\mathrm A,\mathrm B,\mathrm R$ the
bounds are $2,4,4$, respectively. A single incident bridge
contributes at most three. At either outermost site there can be
one more column per bridge. Thus $q\leq4$ in the interior
and $q\leq6$ at the ends. By (\ref{eq:asym}) we may assume that
all dimensions in use are at least two.

When there are two bridges write
\[
               \Delta_v=2(s_v-1)=(2x_1-1)+(2x_2-1)
\]
for the sum of their deviations at cut $v$. This number will tell
us when one of the ten names must be used twice.

\subsection{The third label at a cut}

We shall match the two ends of a cut by keeping track of three
labels. The first two identify the two signs. The third will allow
us to use the extra coordinate in Lemma~\ref{lem:cost}.
A \emph{name} is a local placeholder for a leaf label. At an output
we may choose names separately at each site. On the input we
must name each column once for all outputs of its bridge.
Section~\ref{sec:bases} will turn the two lists of names into
one labeling by taking copies indexed by permutations.

Color the cuts alternately by $d=0,1$. Use the ten output names
\[
       (d,+,0),\quad(d,-,0),\quad(d,+,1),\quad(d,-,1),\quad U_d
       \qquad(d=0,1).
\]
At bit $z\in\{0,1\}$ reserve $(d,\pm,z)$ and, at a long end, also
$(d,\pm,1-z)$. At a donor end reserve one more name, $(d,+,1-z)$
if it is short and $U_d$ if it is long. At either end record the
ordered triple
\begin{equation}\label{eq:triple}
 \big((d,+,z),(d,-,z),H_d(z)\big),\qquad
 H_d(z)=
 \begin{cases}
 U_d&\text{at a long donor end},\\
 (d,+,1-z)&\text{otherwise}.
 \end{cases}
\end{equation}
The third name is reserved unless the end uses only two labels.

We would like to give the $q$ singletons distinct names outside
the reserved sets and the recorded triples. At an endpoint of the line this is possible
by Lemma~\ref{lem:cost}, since for a cut using just two labels we
have $q+3\leq6+3$. At an interior site, if both cuts use two labels
we have $q+3+3\leq10$. If exactly one cut uses two, the only cases
with no room for its third name are, up to exchange of the cuts,
\begin{equation}\label{eq:saturated}
                 (q,c(w),c(w'))=(4,2,4),\quad(3,2,5).
\end{equation}
Indeed $q\leq4$, $c(w')\leq5$ and we need $q+2+c(w')=10$.
We call these sites saturated.

We apply (\ref{eq:count}) at such a site. In both cases $w'>1$,
so there are two bridges. For $c(w')=5$
the end is a long donor and the fractional part of $w'$ exceeds
$\frac{1}{2}$. Thus
\[
 \rho=q+2w+2w'<7,\qquad
 2w'>\begin{cases}2&q=4,\\3&q=3,\end{cases}
 \qquad w<\frac{1}{2}.
\]
At the cut $v$ with weight $w$ we therefore have
\begin{equation}\label{eq:small-end}
 |\Delta_v|=2-2w>8-\rho\geq 2-f-o(1).
\end{equation}
Here and below $r\to\infty$ with $F$ fixed. In the second case
both cuts have absolute deviation greater than one, since $w'>\frac{3}{2}$.

For example, suppose that the two end weights at a site are
$0.3$ and $1.1$, neither requiring an extra label, and $q=4$.
Then $\rho=6.8$ and the count is $2+4+4=10$. Keeping a third
name unused at the first end would require eleven labels.

We shall use the third name at $v$ for one sign of a collapsed
pair. We need this pair and the active pair at $v$ to belong to
the same bridge, with the latter collapsed at the other reading.
To obtain this property we first adjust the order on certain
three-vertex bridges.

\begin{lemma}\label{lem:low-order}
Suppose $\frac{1}{2}\leq f<\frac{3}{5}$. At each $\mathrm{AA}$ junction with
a low incoming step we can arrange that $|\Delta_v|\leq\frac{7}{5}$ at every
cut, by changing only the order of the incoming blocks. At the
preceding level the absolute deviation of this bridge is at most
$\frac{4}{5}+o(1)$. If the preceding junction is $\mathrm{BA}$,
then $|\Delta_v|<1$ there whenever the $\mathrm B$ boundary is through.
All these choices can be made simultaneously for large $r$.
\end{lemma}

\begin{proof}
Let $x$ be the state of the low step. We have
\[
 1<x<\frac{2}{1+f}\leq\frac{4}{3},\qquad
 1+a\longrightarrow x,\qquad
 \alpha\longrightarrow\alpha_0=2-\frac{2}{x}\leq\frac{1}{2} .
\]
The next state $L(x)=1+f+\alpha_0$ exceeds $\frac{2}{1+f}$.
Thus no two low steps are consecutive. Keep the nearest integer
order on the outgoing bridge. With $a'$ its parameter, its
contribution $u_j$ at cut $j$ satisfies
\[
       |u_j|\leq\frac{1+a'}{2},\qquad a'\longrightarrow f+\alpha_0 .
\]
On the incoming bridge start with the nearest integers $b_j$ to
$j\alpha$. By (\ref{eq:deviation}) and (\ref{eq:block-error}),
writing $r_j=j\alpha-b_j$ gives
\[
       |r_j|\leq\frac{1}{2},\qquad \Delta_j=u_j-r_j .
\]
Mark every cut with $|\Delta_j|>\frac{7}{5}$. At a marked cut
\[
 \frac{7}{5}<|\Delta_j|\leq1+\frac{a'}{2}=1+\frac{f+\alpha_0}{2}+o(1).
\]
Since $\frac{4}{5}-f>\frac{1}{5}$ and $\alpha_0\leq\frac{1}{2}$, it follows that
$\frac{1}{5}<\alpha<\frac{3}{5}$ at every marked cut for large $r$.
The bound $|u_j|<1$ also gives
$|r_j|>\frac{2}{5}$ and $\Delta_j r_j<0$. If $r_j>\frac{2}{5}$ then
\[
       r_{j-1}=r_j-\alpha,\qquad r_{j+1}=r_j+\alpha-1
\]
are the only possibilities in $[-\frac{1}{2},\frac{1}{2}]$. Both have absolute
value below $\frac{2}{5}$. For $r_j<-\frac{2}{5}$ the corresponding values are
$r_j-\alpha+1$ and $r_j+\alpha$, with the same bound. Thus no two
marked cuts are consecutive. The increments of $b_j$ at $j,j+1$
are $0,1$ or $1,0$, respectively. Interchange the two blocks
$\mathrm{SS}$ and $\mathrm D$ there. This replaces
\[
 b_j\ \text{by}\ b_j+\operatorname{sgn}(r_j),\qquad
 \Delta_j\ \text{by}\ \Delta_j+\operatorname{sgn}(r_j)
\]
and leaves all other block endpoints unchanged. Each marked
absolute deviation decreases by one.

The new residuals satisfy $|r_j|\leq\frac{3}{5}$. At the $n$-reading
the deviations $E_i$ at block endpoints are $(1+a)r_j$, and the
intermediate value in an $\mathrm{SS}$ block lies between its
endpoint values. Thus
\[
            |E_i|\leq\frac{3}{5}(1+a)\leq\frac{4}{5}+o(1)<1 .
\]
In particular the changed order still gives admissible weights.
At a preceding $\mathrm{BA}$ junction the state update gives
$\delta_{\mathrm B}\to\frac{1+f-x}{2}$. For a through boundary we get
\[
 |\Delta_v|\leq\delta_{\mathrm B}+\frac{3}{5}(1+a)
         =\frac{1}{2}(1+f)+\frac{x}{10}+o(1)<1 .
\]
Each changed order uses only the unchanged order at the next step.
We make the same choices on all copies of a link.
\end{proof}

\begin{lemma}\label{lem:saturated}
At a site in \textup{(\ref{eq:saturated})} one can choose an
incident $\mathrm B$ bridge with the following two properties.
It has a collapsed pair at this site, and its boundary at the cut
of cost two is active only at this reading.
\end{lemma}

\begin{proof}
Use the orders of Lemma~\ref{lem:unitary} with the changes in
Lemma~\ref{lem:low-order}. We first consider the junctions with
a $\mathrm B$ bridge.

At $\mathrm{AB}$ the incoming bridge is unchanged. At a through
$\mathrm B$ boundary,
\[
             |\Delta_v|\leq\frac{1}{2}+\frac{\delta}{1+\delta}<1 .
\]
This excludes the cut of cost two. If $q=4$ the $\mathrm B$ site
must be of type $\mathrm{SS}$. If $q=3$ a site of type $\mathrm D$
would have a through boundary on one side, whereas both deviations
exceed one in absolute value. Thus the site is again of type
$\mathrm{SS}$ and has a collapsed pair.

At $\mathrm{BA}$ every $\mathrm B$ site has a collapsed pair.
For an unchanged $\mathrm A$ bridge the state update
$x_{\mathrm A}=3+f-\frac{4}{x_{\mathrm B}}$ gives $2\delta+a\to f$.
Hence a through $\mathrm B$ boundary satisfies
\[
          |\Delta_v|\leq\delta+\frac{1+a}{2}=\frac{1+f}{2}+o(1)<1 .
\]
For a changed bridge use Lemma~\ref{lem:low-order}.

At $\mathrm{RB}$ we have $q\leq3$, with equality only if the
$\mathrm B$ site is of type $\mathrm{SS}$. At a double $\mathrm B$
root use identical orders on the two links. Then $q$ is even,
so $q=4$ and both sites are of type $\mathrm{SS}$. In either
case the two boundaries of this block are internal to its group,
hence active only at the $n$-reading.

We exclude the remaining junctions. At $\mathrm{AR}$ and at a
double $\mathrm R$ root each contribution has absolute value at
most $\frac{1}{2}$. At a double $\mathrm A$ root we have $q\leq2$.
At $\mathrm{RR}$ two consecutive low steps imply
\[
           1+f<L(x)<\frac{2}{1+f},\qquad f<\sqrt2-1 .
\]
Here $q\leq3$ and $|\Delta_v|\leq\frac{3}{2}$, contradicting
(\ref{eq:small-end}).

At $\mathrm{AA}$ only the second case of (\ref{eq:saturated}) is
possible. It requires $\rho>6$. A high incoming step gives
$\rho=5+f+o(1)<6$ by (\ref{eq:meetings}) and (\ref{eq:rho}).
For a low incoming step use
\[
 |\Delta_v|\leq
 \begin{cases}
 \frac{3}{2} & f<\frac{1}{2},\\[3pt]
 \frac{7}{5} & \frac{1}{2}\leq f<\frac{3}{5},\\[3pt]
 \frac{1+L(x)}{2}+o(1)& f\geq\frac{3}{5} .
 \end{cases}
\]
The middle bound is Lemma~\ref{lem:low-order} and $\frac{7}{5}<2-f$ in that range.
In the last case $L(x)>1+f>\frac{2}{1+f}$, so the next step is high
and Lemma~\ref{lem:choice} gives $L(x)<1+2(1-f)$. Each bound
contradicts (\ref{eq:small-end}) for large $r$.
\end{proof}

At each saturated site fix a bridge as in Lemma~\ref{lem:saturated},
independently of the bits. Give the plus column of its collapsed
pair the unreserved third name in (\ref{eq:triple}). We impose
the same equality on the input. At the opposite end of the cut
the weight is $2-w>\frac{3}{2}$, and at the other reading the active
boundary is collapsed. Hence its third name receives at most one
prescription. Give the remaining singletons distinct names
outside all reserved sets and recorded triples. This assignment
can be made using only the bits at short
ends, since the set reserved at a long end is independent of its
bit. Make identical choices for identical copies of a reading.

\subsection{Names on the input of a bridge}
Write $(p_c,m_c,h_c)$ for the input names at a boundary $c$.
Its two columns use $p_c,m_c$. We retain all three names at an
active boundary and only the two sign names at a collapsed one.
At an exterior boundary we retain only $p_c$ for its one column.
Each middle column keeps its name wherever it occurs. Thus if the
collapsed boundary $i$ supplies the plus column at a saturated site
and $j$ is the active boundary of cost two, the required equality
is $p_i=h_j$.

\begin{lemma}\label{lem:input-names}
Ten input names suffice on each bridge. At every site of every
output the retained names are distinct except for the prescribed
equalities between a third name and a singleton.
\end{lemma}

\begin{proof}
For $\mathrm A$ and $\mathrm R$ alternate two disjoint triples on
the block boundaries, including the exterior ones. Use a third
disjoint triple inside each $\mathrm{SS}$ block and the tenth
name for the middle column of each $\mathrm D$. Each site meets
only one block and its boundaries.

For $\mathrm B$ consider a group $\mathrm D(\mathrm{SS})^{\ell-1}
\mathrm D$ of $2\ell$ real rows, $\ell\geq2$. Include the two
outer boundaries and number the boundaries $u_0,\ldots,u_{2\ell}$. List the sites of both
readings together as follows.
\[
\begin{array}{c|l}
 \text{index}&\text{site}\\ \hline
 2j-1& \text{the $j$th pair of rows in the $k$-reading}\\
 2j,\ 0<j<\ell&\text{the $j$th $\mathrm{SS}$ block in the $n$-reading}\\
 0,\ 2\ell&\text{the first and last $\mathrm D$ in the $n$-reading}
\end{array}
\]
At an interior index $i$ the flanking boundaries are $u_{i-1}$
and $u_{i+1}$, and $u_i$ is collapsed. At the two ends the flanks
are $u_0,u_1$ and $u_{2\ell-1},u_{2\ell}$, respectively.

Give each of the three names at $u_j$ the integer interval
\[
                  [j-1,j+1]\cap[0,2\ell].
\]
Here we count all three names even at a collapsed or exterior
boundary.
The two middle columns have intervals $[0,1]$ and
$[2\ell-1,2\ell]$. At most $3\cdot3+1=10$ intervals cover any
index. Each prescribed equality identifies $h_{u_j}$ with
the plus name $p_{u_i}$ for $|i-j|=1$. These identifications are disjoint
since each active boundary receives at most one prescription and
each collapsed pair is selected at most once. Replace each
identified pair of intervals by its union. They overlap, so the
union is an interval and the count at any index cannot increase.

Process these intervals in order of increasing left endpoint.
At most nine earlier intervals contain the current left endpoint.
Choose any name not used by them. Thus intersecting intervals
have distinct names. In an identified pair both names are retained
together only at the prescribed index $i$, since at $j$ the
boundary $u_j$ is collapsed.

Consecutive pieces share only their common boundary. Permute the
ten names of the next piece so that its initial ordered triple
agrees with the final triple of the preceding piece. No site
meets the interiors of two pieces, so this gives the required
assignment on the entire bridge.
\end{proof}

\section{Compatible changes of basis and the array}\label{sec:bases}
We now prove Proposition~\ref{prop:array}. There are two
compatibility problems. First, each column of a bridge must
have the same leaf label at all outputs, even if it belongs to
a pair at one output and is a singleton at another. We resolve
this by taking copies indexed by permutations and matching the
two ends of each cut. Second, a rotation in (\ref{eq:rotations})
acts on a whole site and could disturb the next cut. We introduce
auxiliary tensor factors to carry the rotation past that cut.

\subsection{From names to labels}
Fix $a\in F$ and consider the row family (\ref{eq:first}) for
all $B\in\cD_F$. The column family is treated in the same way,
fixing $b$ instead. All vertices at a given level have the same
dimension and the same reading for each incident link.
First fix the scalar orders for both families, including the
changes of Lemma~\ref{lem:low-order}. By (\ref{eq:asym}) the
dimensions in either variable are constant on the prescribed
levels. Hence, at a fixed pair of levels, both lists of weights,
their donor ends and the choices at saturated sites can be taken
identical. Thus we may work with one representative of each
link and repeat the construction on all its bridges. For a double
root keep the two copies separate, reading one branch backwards
to the root and the other forwards. The copy bit ensures that
the branches never meet again. Include every output of each
bridge meeting $F$. At an endpoint outside $F$ only one of these links
occurs. There we use the one-pair grouping and no extra label,
since (\ref{eq:fill}) is not imposed there.

Consider the active boundaries of the links in this sequence.
Make a graph with one vertex for each boundary active at one
or both readings, counting a through boundary only once. Join
two boundaries if their pairs occur at the same cut of a shared
output. Each vertex has at most one
neighbor on either side. Each component is a path along the
sequence, possibly a single vertex. A path visits an output at
most once. Indeed, upon entering a link at one reading it can
only leave at the other. A boundary collapsed at one reading
can only be an endpoint of a path.

The bit in Lemma~\ref{lem:plane} must be the same for both
pairs at a cut and for both readings of a through boundary.
This is why we use one bit for each path. For $\ell$ paths,
tensor each scalar bridge unitary with the identity on
\[
                (\bC^2)^{\otimes\ell}\otimes\ell^2(S_{10}).
\]
Identify both sets of names with $\{1,\ldots,10\}$ in fixed orders.
In the copy indexed by a permutation $\beta$, a column of input
name $r$ has actual label $\beta(r)$. All bit coordinates are
allowed. For a fixed label $j$ the part of this column assigned
to $j$ is the range of the diagonal projection
\[
 P_j(r)e_\beta=\mathbf1_{\{\beta(r)=j\}}e_\beta
       \qquad(\beta\in S_{10}),
\]
tensored with the identity on the bits. This specifies the input
spaces before any choice of basis at the outputs.

At each site of each output of a link, fix the bits and
choose a permutation from input names to output names. Send the triple
$(p_c,m_c,h_c)$ of each active boundary there to
(\ref{eq:triple}), with $z$ the bit of its path. Send the singleton
names to their assigned names at the site. By
Lemma~\ref{lem:input-names} the partial map is injective, including
at a prescribed coincidence where the two requests are identical.
Extend it to a permutation $\kappa$ in the fixed order of unused
names, independently of $\beta$. Change the permutation coordinate by
\begin{equation}\label{eq:permutation}
          \beta\longmapsto\beta\kappa^{-1},\qquad
          (\beta\kappa^{-1})(\kappa(r))=\beta(r).
\end{equation}
Thus the part of a column with label $j$ is sent onto the
coordinate subspace for the same label at this site. The key
point is that we permute the copies, so different sites can
use different permutations without changing the input.

Next, on the bit of the $i$th pair at a cut apply
\[
       e_t\longmapsto J^ta_i\quad\text{at the left site},\qquad
       e_t\longmapsto J^tb_i\quad\text{at the right site},
\]
as in (\ref{eq:plane}). Each is a real orthogonal matrix. The two
cuts at a site use different bits. The singleton assigned to a
given label still gives exactly its prescribed coordinate projection.
Indeed, although $\kappa$ may use every bit, the prescribed
singleton name uses only short-end bits. Their rotations are
diagonal, and the other bits are unrestricted.
As in (\ref{eq:pair}), choose the phases of successive sites so
that the right and left coefficients of the plus column have
the same phase. This leaves a single common scalar of modulus
one for the pair. It does not affect its span.

\subsection{Identifying the ends of a cut}
When two bridges meet a cut, the pairs they supply must induce
the same map between the copies at the two ends if we are to
apply Lemma~\ref{lem:plane}. We first explain
how to adjust one end without changing the other.

Before the output changes of basis, multiply the bridge unitary
on the right on a pair of columns by
\begin{equation}\label{eq:pair-change}
 \begin{pmatrix} E_+&E_-\\ E_-&E_+\end{pmatrix},
 \qquad E_\pm=\frac{1}{2}(I\pm Q),
\end{equation}
where $Q$ is real orthogonal on the copies. This matrix acts as
$I$ on $(\xi,\xi)$ and as $Q$ on $(\xi,-\xi)$, so it is unitary.
At an active reading Lemma~\ref{lem:unitary} gives the same
left component and opposite right components. With the common
phase suppressed, the normalized components change by
\[
 \begin{pmatrix}
 \sqrt{x}\,I&\sqrt{x}\,I\\
 \sqrt{1-x}\,I&-\sqrt{1-x}\,I
 \end{pmatrix}
 \begin{pmatrix}E_+&E_-\\ E_-&E_+\end{pmatrix}
 =
 \begin{pmatrix}
 \sqrt{x}\,I&\sqrt{x}\,I\\
 \sqrt{1-x}\,Q&-\sqrt{1-x}\,Q
 \end{pmatrix}.
\]
We keep the input decomposition fixed. Although
(\ref{eq:pair-change}) mixes the two columns, each new column
is still an isometry on its original label subspace since
$xI+(1-x)Q^*Q=I$.

Require $Q$ to preserve the path bit and the three values of
$\beta$ on the input triple. If the pair is collapsed at the
other reading, require also $Q^2=I$. Then $E_+,E_-$ are
orthogonal projections with sum $I$. At the collapsed site
the normalized components, up to a common embedding, become
\[
 [\alpha I\ \ \alpha'I]
 \begin{pmatrix}E_+&E_-\\ E_-&E_+\end{pmatrix}
 =[\alpha E_++\alpha'E_-\ \ \alpha'E_++\alpha E_-],
 \qquad |\alpha|=|\alpha'|=1 .
\]
Each entry is unitary and commutes with $P_j(p_c)$ and
$P_j(m_c)$ for every $j$. Thus both singletons keep their
labeled range projections. For a pair collapsed at both
readings take $Q=I$.

\begin{lemma}\label{lem:path}
The matrices $Q$ can be chosen simultaneously so that, at each cut,
all its pairs have the same relative map $G_t$ on the other
coordinates for a fixed path bit $t$. The map preserves the three
ordered actual labels of \textup{(\ref{eq:triple})} at the two ends.
\end{lemma}
\begin{proof}
Fix a path, its bit $t$ and an ordered triple of distinct actual
labels. At a boundary $c$ restrict to copies with these values
of $(\beta(p_c),\beta(m_c),\beta(h_c))$. Use the corresponding
restriction on (\ref{eq:triple}) at each end. Omitting the current
bit, all these spaces have dimension $7!\,2^{\ell-1}$. Their bases
are indexed by the other bits and the order of the remaining
seven labels relative to increasing order.

Let $L,R$ be the maps from this input space to the two end
spaces, given by (\ref{eq:permutation}) and all rotations except
that of the current bit. They are onto isometries by the triple
condition. In the indicated bases their matrices are independent
of the values of the three labels. Indeed $\kappa$ permutes the
seven remaining positions independently of the labels occupying
them, and the bit rotations do not involve $\beta$.
After (\ref{eq:pair-change}) the two maps are $L$ and $RQ$.
Thus $L\xi$ on the left is matched with $RQ\xi$ on the right.
For two pairs at the same cut equality of the relative maps means
\begin{equation}\label{eq:path}
 RQL^{-1}=R'Q'(L')^{-1}
       \quad\Longleftrightarrow\quad Q'=(R')^{-1}RQL^{-1}L'.
\end{equation}
Use the same $Q$ for the two readings of any one boundary.
Along the path (\ref{eq:path}) determines every $Q$ from the
first one. The last is $A Q_{\rm first} B$ for some orthogonal
matrices $A,B$.

If only one endpoint requires an involution, start there with $I$.
If both do, choose an orthogonal involution $J_0$ with
$J_0(BA)J_0=(BA)^{-1}$. Indeed, on each real rotation plane of
$BA$ take a reflection and on each real eigenline take the identity.
Then
\[
              (AJ_0B)^2=A(BA)^{-1}B=I .
\]
Take $Q_{\rm first}=J_0$. For an isolated vertex or a path with
no endpoint condition one can start with $I$.
Make identical choices for all ordered triples and take the
direct sum over them and over $t$. Different boundaries use
disjoint input pairs, so all the changes are simultaneous.
\end{proof}

For fixed $t$ and a fixed triple the normalized vectors at the cut
now have the form
\begin{equation}\label{eq:grouped}
 \big(\sqrt{x_i}\,J^ta_i\otimes\xi,\
       \sigma\sqrt{1-x_i}\,J^tb_i\otimes G_t\xi\big).
\end{equation}
For fixed $\sigma,t$ the inner product of the vectors for
$i,\xi$ and $k,\eta$ is
\[
 \left(\sqrt{x_ix_k}\langle a_i,a_k\rangle
 +\sqrt{(1-x_i)(1-x_k)}\langle b_i,b_k\rangle\right)
 \langle\xi,\eta\rangle
 =\delta_{ik}\langle\xi,\eta\rangle
\]
by Lemma~\ref{lem:plane}, since the same $G_t$ occurs in both.
Different triples have orthogonal supports at each end.

For a fixed actual label $j$, the permutation at either end
satisfies $\beta(d,\sigma,t)=j$. The four choices of $(\sigma,t)$
have disjoint permutation supports, even when $J^ta_i$ uses both
physical bit coordinates. Indeed
\[
                   P_j(r)P_j(r')=\delta_{r,r'}P_j(r).
\]
Different cuts at a site have different colors. The singletons
avoid all reserved axes, including at a saturated site where
only an unreserved name is reused. Thus all normalized components
with the same label are orthonormal, as required in
(\ref{eq:first}) and (\ref{eq:second}).

At a long end the full axis of the group with bit $t$ is
$e_{1-t}$. It fills the whole corresponding subspace there,
since $\xi$ and $G_t\xi$ each range over the entire space for
their triple. Only the remaining line needs to be matched across
the cut.

Taking $G_t$ to be the direct sum over the ordered triples,
we identify the two ends of the cut by the unitary
\begin{equation}\label{eq:transport}
        T_v=\sum_{t=0}^1 e_te_t^*\otimes G_t .
\end{equation}
The subscript $v$ distinguishes this map from the graph operator
$T=GG^\tp$. We do not require $G_0=G_1$. On a remaining line
the bit is $t$ at both ends, so (\ref{eq:transport}) gives its
relative map. Even when the sum of the weights is integral and
no line remains, $T_v$ still matches the third label at the two
ends. We need this when the other family has fractional part $\frac{1}{2}$.

\subsection{A change of basis on a neighboring cut}
A rotation at site $v$ may change a vector on the cut between
$v-1$ and $v$. To keep that line fixed we will apply the conjugate
rotation at $v-1$. The difficulty is that this conjugate might
mix different labels there. The identity
\[
 \Sigma(A\otimes I)\Sigma^*=I\otimes A,\qquad
 \Sigma(\xi\otimes\eta)=\eta\otimes\xi,
\]
moves the entire change of basis to a second copy. We shall
use this identity on the coordinates left over after fixing the
bit and the three labels. The issue is to realize this interchange
by the same input operation at both readings.

At either end of a cut of color $d$, denote by $C_d$ the
permutation of the copies interchanging the first and third
names in (\ref{eq:triple}), with the physical bit $z$ fixed.
Explicitly, compose $\beta$ on the right by the transposition of
$(d,+,z)$ and $H_d(z)$. The transpositions may have different
names at the two ends, but interchange the same two positions
of the ordered triple.

\begin{lemma}\label{lem:exchange}
We can further amplify the construction of Lemma~\ref{lem:path},
leaving the input labels and the reserved coordinate projections
tensored with the identity. Then $T_v$ intertwines $C_d$ at its
two ends. Moreover, suppose an operator preserves the bit and the
three actual labels at this cut, and is the identity on the
auxiliary factors assigned to its path. After conjugation by
$T_v$ it is diagonal in the original copy coordinates, with
entries on the auxiliary factors depending only on this bit and
triple. The assertion also holds in the reverse direction.
\end{lemma}
\begin{proof}
For each path and each $t=0,1$ add a copy of the original space
of bits and permutations with the bit of this path omitted.
On this factor duplicate the site permutations with the omitted
bit set to $t$, and all bit rotations except that of this path.
The original input labels ignore these new factors. Separate
copies for $t=0,1$ allow us to make both choices without
conditioning an output change on a bit which itself rotates.

Fix a path and a value $t$ of its bit. On the original space
fix the three actual labels as in Lemma~\ref{lem:path}. On the
auxiliary copy for this path and $t$, independently fix its
own three labels. Write $E$ for the space of the remaining
coordinates in either copy. The two incidence maps are the
same $L,R$ in both copies of $E$, since they are independent of
the three label values and omit just the current bit rotation.

In (\ref{eq:pair-change}) replace $Q$ on these factors by
$(Q\otimes Q)\Sigma$, with $\Sigma$ acting on $E\otimes E$.
This leaves both triples fixed. Since $\Sigma$ commutes with
$Q\otimes Q$, the new operator is still an involution whenever
$Q$ is. If $G_t=RQL^{-1}$
on this triple, then
\begin{equation}\label{eq:swap}
 (R\otimes R)(Q\otimes Q)\Sigma(L^{-1}\otimes L^{-1})
                       =(G_t\otimes G_t)\Sigma .
\end{equation}
Thus both pairs at a cut have the same new relative map.
On each remaining auxiliary factor, including the copy for $1-t$,
solve (\ref{eq:path}) on the whole factor with its duplicated
site maps. These maps are orthogonal and may be used without
restricting to a triple, since the auxiliary factors carry no
input labels. Make this choice independently of the original
permutation and all the other auxiliary factors. The reflection
argument of Lemma~\ref{lem:path} gives the endpoint involutions.
Tensor these maps with (\ref{eq:swap}) and take direct sums over
the two triples and $t$. Each input pair uses only its own
operation (\ref{eq:pair-change}), so the same auxiliary factor can
be used in this way on different paths.

In these bases $C_d$ interchanges the first and third label
values and fixes the remaining coordinates. In particular, the
seven unused labels keep the same order. The maps just constructed
are independent of the three values, so
$T_v C_d^{\rm left}=C_d^{\rm right}T_v$.
On each fixed pair of triples the resulting map has the form
$(G_t\otimes G_t)\Sigma\otimes H$, with $H$ acting on the other
factors. Hence
\[
 T_v(A\otimes I\otimes B)T_v^*
             = I\otimes G_t A G_t^*\otimes HBH^* .
\]
By linearity this gives the assertion for every operator in
the lemma. For clarity, fix the bit $t$ and an ordered triple
$\mathbf j=(j_1,j_2,j_3)$. At the right end the corresponding
projection on the original coordinates is
\[
 P_{t,\mathbf j}=e_te_t^*\otimes
 P_{j_1}((d,+,t))P_{j_2}((d,-,t))P_{j_3}(H_d(t)),
\]
where $H_d(t)$ is evaluated at that end and we suppress the
identity on the other bits. For any operator $B_0$ as in the
lemma, we have
\begin{equation}\label{eq:controlled}
        T_v B_0 T_v^*
           =\sum_{t,\mathbf j}P_{t,\mathbf j}\otimes B_{t,\mathbf j}.
\end{equation}
Here $B_{t,\mathbf j}$ acts only on the auxiliary factors already
used by $B_0$ and those of the current path. Indeed $H$ is a
tensor product over the remaining factors, so conjugation by $H$
leaves every unused factor untouched. The same computation with
$T_v^*$ proves the assertion in the reverse direction. Additional
tensor factors can be carried along throughout.
\end{proof}

\subsection{Using the same identification in both families}
Take the tensor product of the copy spaces for all the sequences
of links just considered, with independent factors for the two
families. This is finite since $F$ and all the scalar matrices are
finite. In a given $\cH_{ab}$ only the two relevant factors will
be used. Denote the two maps (\ref{eq:transport}) by
$T_v^{\rm row},T_v^{\rm col}$.

A row label puts no restriction on the column copies. On the row
outputs apply $O_v$ to the column copies at site $v$, where
$O_1=I$ and $O_{v+1}=T_v^{\rm col}O_v$. The new relative map is
\[
 (I\otimes O_{v+1})(T_v^{\rm row}\otimes I)(I\otimes O_v^*)
     =T_v^{\rm row}\otimes T_v^{\rm col}.
\]
Do the same on the column outputs using $T_v^{\rm row}$. Full
axes and singletons are unchanged as subspaces.
In both families the fractional lines now have the form
\begin{equation}\label{eq:joint}
       \big(\sqrt{\theta}\,\xi,\ \sigma\sqrt{1-\theta}\,T_v\xi\big),
       \qquad T_v=T_v^{\rm row}\otimes T_v^{\rm col}.
\end{equation}
The signs of both lines of either family can be reversed at any
specified cuts by multiplying the outputs at successive sites
by scalars of ratio $-1$ at just those cuts. This does not change
$T_v$. Lemma~\ref{lem:exchange} applies to (\ref{eq:joint}) by
using it on each factor.

\subsection{Decomposing the copy space into planes}
Suppose the fractional parts are $p+\frac{1}{2},p$, where $0<p<\frac{1}{2}$.
Take the row family first if its fractional part is larger,
and transpose the array otherwise. Identify the right space
with the left by $T_v$. By Lemma~\ref{lem:exchange} the two
first-third interchanges, say $C_d^{\rm row},C_d^{\rm col}$,
are the same at both ends under this identification. Put
\[
                J=\mathrm i\, C_d^{\rm row}\otimes C_d^{\rm col}.
\]
Then $J^*=-J$ and $J^2=-I$. Fix both bits. The simultaneous
interchanges pair distinct subspaces with prescribed ordered
triples. Choose a coordinate basis in one subspace of each pair
and for each basis vector $e_0$ put $e_1=Je_0$. This decomposes
the joint copy space into orthogonal planes.

In each family the ordered triples on this plane have the form
\[
                 e_0:\ (j_0,j_*,j_1),\qquad
                 e_1:\ (j_1,j_*,j_0).
\]
The labels $j_0,j_*,j_1$ are local to each family. The row and
column triples need not agree. The extra axis for $j_i$ is
$Je_i$ at its donor end. In both families choose the sign in
(\ref{eq:joint}) to be negative for the first name and positive
for the second. The corresponding perpendiculars then have
signs $+,-$, respectively. Thus the first name gives the two
indices $0,1$ in (\ref{eq:local-array}) and the second gives
the index $*$. Apply $U_L$ on the left of the family of fraction
$p+\frac{1}{2}$ and $U_R$ on the right of the family of fraction $p$,
as in (\ref{eq:rotations}).

For clarity, these changes preserve the total reservation of each
label in the family being changed. At the donor end both exchanged
names are reserved. Their union for a given label is invariant,
and the second name is fixed. At a long donor end we interchange
the first name with $U_d$, leaving the full axes with names
$(d,\pm,1-z)$ unchanged. The other family's copies are unrestricted
in these reservations. In particular a third name used for a
singleton at a short end of cost two is never exchanged on an
output of its own family. Thus the sums in (\ref{eq:local-array})
fill exactly the complements of the changed bridge projections
within their reservations.

\subsection{Continuing the changes along the sites}
The unitary at a site acts on all columns of an output. We need
to check that the change just prescribed on one cut leaves the
solutions at every other cut valid.

\begin{lemma}\label{lem:continue}
The changes \textup{(\ref{eq:rotations})} can be made
simultaneously on all cuts of $\cH_{ab}$, by changes of basis on
the outputs of each family.
\end{lemma}
\begin{proof}
Continue a change at the right end of cut $v$ to the right, and
one at its left end to the left, in the same family. Explicitly,
for a change $B$ use
\begin{align*}
 &B_{v+1}=B,\quad B_{j+1}=T_jB_jT_j^*\quad(j\geq v+1),
                       && B_j=I\quad(j\leq v),\\
 \text{or}\quad &B_v=B,\quad B_j=T_j^*B_{j+1}T_j\quad(j<v),
                       && B_j=I\quad(j>v).
\end{align*}
On every other cut $j$ we then have
\begin{equation}\label{eq:continued}
                         B_{j+1}T_j=T_j B_j .
\end{equation}

We verify that Lemma~\ref{lem:exchange} applies at each crossing.
At the first one the rotation uses only the names of the other
color and no auxiliary factors. It therefore preserves the bits
and triples of the cut to be crossed. After crossing, it has
the form (\ref{eq:controlled}) in the two families, with one
projection $P_{t,\mathbf j}$ on each original factor. In particular
it preserves every original coordinate projection. The auxiliary
factors of the next cut are still unused, since each path visits
this output at most once. Induction now gives (\ref{eq:controlled})
at every subsequent crossing, with the projections determined
by the last cut crossed.

At a site such a continued operator commutes with the first-third
interchanges for the last cut crossed. Indeed it commuted with
them before crossing, and $T_j$ intertwines them. It also commutes
with those of the other color since they fix its controlling bits
and triples. Thus it commutes with any local rotation introduced
there, by (\ref{eq:rotations}). Two local rotations introduced at
that site use different colors and commute as well.

For each family multiply the continued changes at every site in
one fixed order, inserting identities where necessary. To check
cut $v$, move its own change to the left of the product so it
acts last. With products taken in that same order, the remaining
changes satisfy
\[
  B_R T_v=\Big(\prod_k B_{v+1}^{(k)}\Big)T_v
         =T_v\Big(\prod_k B_v^{(k)}\Big)=T_vB_L
\]
by (\ref{eq:continued}). We have used no commutation relation
between two previously continued operators. Each factor preserves
the bits and the labels of this cut, by (\ref{eq:controlled})
or, for a neighboring local rotation, by the choice of colors.
In particular the products preserve the full axes and the extra
coordinate. On the line in (\ref{eq:joint}) we have
\[
 (B_L\oplus B_R)
 \begin{pmatrix}\sqrt\theta\,\xi\\ \sigma\sqrt{1-\theta}\,T_v\xi\end{pmatrix}
 =
 \begin{pmatrix}\sqrt\theta\,B_L\xi\\ \sigma\sqrt{1-\theta}\,T_v B_L\xi\end{pmatrix}.
\]
As $B_L\xi$ ranges over the same label subspace as $\xi$, only
the prescribed local rotation affects the span for that label.
All these changes act on the outputs, identically on both
incident bridges in a family. Thus the input spaces remain fixed.
\end{proof}

\subsection{The entries and their ranks}
\begin{proof}[Proof of Proposition~\ref{prop:array}]
At each cut use the ordered actual labels of the two families
to specify the row and column of each projection. We describe
the three cases of (\ref{eq:half}).

If the common fractional part is $\theta>0$, choose the signs
in (\ref{eq:joint}) to agree. Fix the two bits and the two
ordered triples. For each sign put the projection on
\[
             \big(\sqrt{1-\theta}\,\xi,-\sigma\sqrt\theta\,T_v\xi\big)
\]
in the entry given by the corresponding row and column sign
labels, with $\xi$ varying over this subspace. It is the
perpendicular required by both families. If $\theta=0$ both
sides are already full.

If the fractions are $\frac{1}{2}$ and zero, use the third label of
the integral family for both perpendiculars of the other family.
Indeed the two vectors
\[
                 2^{-\frac{1}{2}}(\xi,T_v\xi),\qquad
                 2^{-\frac{1}{2}}(\xi,-T_v\xi)
\]
give orthogonal subspaces. They fill exactly the two extra axes,
since $T_v$ preserves the third label at both ends.

For fractions $p+\frac{1}{2},p$ with $0<p<\frac{1}{2}$, identify the right
end with the left by $T_v$ and use (\ref{eq:local-array})
after the rotations (\ref{eq:rotations}). By Lemma~\ref{lem:continue}
these are the required complements at every cut simultaneously.
In a fixed row or column the different cuts have disjoint
reservations. Within a cut the different planes are orthogonal
and the sums for one label in (\ref{eq:local-array}) are
orthogonal. This proves orthogonality also for pieces placed
in the same entry.

Write $A_c=\sum_{B\ni b}A_{cB}^{ab}$ and
$D_j=\sum_{C\ni a}D_{Cj}^{ab}$. They are projections by the
orthogonality proved after (\ref{eq:grouped}) and the subsequent
unitary changes of basis. For labels beyond ten take empty bridge
inputs. Multiplying the block row of (\ref{eq:first}) at $b$
by its adjoint gives
\[
 \sum_{c\in\cL_a} A_{cB}^{ab}
       =\frac{\sum_{b'\in B}X_{ab'}}{X_{ab}}\,I .
\]
The same calculation in (\ref{eq:second}) applies to $D_{Cj}^{ab}$.
Summing over bridges and using (\ref{eq:rho}) gives
\begin{equation}\label{eq:balance}
 \sum_{c\in\cL_a}(I-A_c)
 =\left(L_a+L_b-\frac{(XT)_{ab}}{X_{ab}}\right)I
 =\sum_{j\in\cL_b}(I-D_j).
\end{equation}
Every projection already placed subtracts the same operator
from both sides. The remaining projections in each row and
column are coordinate projections, since every fractional
reservation has been filled. For each coordinate, (\ref{eq:balance})
gives equally many rows and columns still requiring it. Match
them by a bijection and put the coordinate projection in each
matched entry. Summing within each entry gives $M_{cj}^{ab}$
satisfying (\ref{eq:fill}).

For integral $\lambda=M$ this last matching is all that is
needed. There is only one row vertex $o$ and no bridges. Before
averaging we may take $M_{cj}^{oo}=\delta_{cj}I$ on $\cH_{oo}$
for the $M$ leaves, since both sums in (\ref{eq:fill}) are then
$I$.

It remains to obtain the correct ranks. Let $d$ denote the common
dimension of the copy space before averaging, with $d=1$ when
there are no bridges.
Number the leaves at each vertex cyclically. Let $L$ be a common
multiple of the possible $L_a$. Take the direct sum over
$0\leq u,v<L$ of the constructions obtained by the shifts
\[
 c\longmapsto c+u\pmod{L_a},\qquad
 j\longmapsto j+v\pmod{L_b}.
\]
Use the same row shift for all bridges at fixed $a$ and the same
column shift for all bridges at fixed $b$, in each case at all
outputs. The shifts are independent even if $a=b$. The new amplification is
$s=dL^2$, which also clears the denominators in Lemma~\ref{lem:Y}.

With $X$ now denoting the amplified matrix, the input dimensions
are constant in $c$ and in $j$, respectively. By unitarity they are
\[
 \frac{1}{L_a}\sum_{b'\in B}X_{ab'}=Y_{cB},\qquad
 \frac{1}{L_b}\sum_{a'\in C}X_{a'b}=Y_{Cj}.
\]
Each ordered pair of labels occurs $\frac{L^2}{L_aL_b}$ times at each
entry. Hence the ranks are constant, and (\ref{eq:balance}) gives
\begin{align*}
 L_aL_b\operatorname{rank} M^{ab}_{cj}
 &=\sum_{c',j'}\Tr M^{ab}_{c'j'}
   =\Tr\sum_{c'}(I-A_{c'})\\
 &=(L_a+L_b)X_{ab}-(XT)_{ab}=L_aL_bY_{cj}.
\end{align*}
Identify each input with $\cK_{ij}$ in the same way at all its outputs.
\end{proof}

\section{Proof of Theorem~\ref{thm:main}}\label{sec:proof}

We return to Proposition~\ref{prop:limit}. Lemma~\ref{lem:pp}
has already given the index estimate at each finite stage.
We use Proposition~\ref{prop:array} to choose the embeddings
with small error. The contraction on the relative commutants
will follow from the multiplicities alone.

For one step of the construction, keep the notation of
Sections~\ref{sec:graph} and~\ref{sec:lin}. For $x$ as in
(\ref{eq:finite}), set $x'=X^\tp x$. Then
\[
 G^\tp x'=Y^\tp G^\tp x,\qquad Z_{x'}=\Lambda Z_x .
\]
The two equalities follow from (\ref{eq:paths}) and $Xh=\Lambda h$.
At the new stage we use the spaces
\[
 E'_b=\bigoplus_a E_a\otimes\cH_{ab},\qquad
 F'_j=\bigoplus_{b\in j}E'_b .
\]
Our aim is to construct the horizontal inclusions in the diagram
\[
 \begin{array}{ccc}
 \cB(x)&\lhook\joinrel\xrightarrow{\hspace*{9mm}Y\hspace*{9mm}}&\cB(x')\\
 \cup&&\cup\\[-2pt]
 \cA(x)&\lhook\joinrel\xrightarrow{\hspace*{9mm}X\hspace*{9mm}}&\cA(x').
 \end{array}
\]

\subsection{The embeddings}
We specify the blocks of $U^{aj}$ in (\ref{eq:U}). For
$a,b\in F$, $c\in\cL_a$ and $j\in\cL_b$, take an isometry
$W^{ab}_{cj}\colon\cK_{cj}\to\cH_{ab}$ with range projection
$M^{ab}_{cj}$. Together with the isometries of
Proposition~\ref{prop:array}, this gives
\[
 \begin{aligned}
 U^{aB}_{b,c}&=\left(\frac{X_{ab}}{\sum_{b'\in B}X_{ab'}}\right)^{\frac{1}{2}}
                W^{ab}_{cB}
      &&(a\in F,\ B\in\cD_F,\ b\in B,\ c\in\cL_a),\\
 U^{aj}_{b,i}&=W^{ab}_{ij}
      &&(a,b\in F,\ j\in\cL_b,\ i\ni a).
 \end{aligned}
\]
In the first line all bridge inputs vanish, so (\ref{eq:first})
gives unitarity. In the second line the range projections sum to
$\sum_cM^{ab}_{cj}+\sum_{C\ni a}D^{ab}_{Cj}=I$ by (\ref{eq:fill}).
For the remaining $a,j$ choose arbitrary unitaries in (\ref{eq:U}).
Indeed, when $b\in F$ and all vertices of $i$ belong to $F$,
each nonzero block of $V^{bi}$ is covered by one of the two displayed
cases. A bridge $j$ meeting $F$ may extend outside $F$, which
is why we retained all its outputs in (\ref{eq:first}).

After regrouping the direct sums we have a unitary
\[
 \mathcal U_j=\bigoplus_a I_{E_a}\otimes U^{aj}
     \colon \bigoplus_i F_i\otimes\cK_{ij}\longrightarrow F'_j.
\]
Embed $z\in\cB(x)$ into $\cB(x')$ by
\begin{equation}\label{eq:embed}
 z\longmapsto
 \left(\mathcal U_j\left(\bigoplus_i z_i\otimes I_{\cK_{ij}}\right)
                 \mathcal U_j^*\right)_j .
\end{equation}
On $\cA(x)$ the map is independent of $U^{aj}$, since
$\mathcal U_j$ acts trivially on each $E_a$. It is given by
\[
 (z_a)_a\longmapsto
 \left(\bigoplus_a z_a\otimes I_{\cH_{ab}}\right)_b\in\cA(x').
\]
To check trace preservation on minimal projections, use
$Z_{x'}=\Lambda Z_x$ and (\ref{eq:paths}) to obtain
\[
 \sum_bX_{ab}\alpha'_b=\frac{(Xh)_a}{\Lambda Z_x}=\alpha_a,
 \qquad
 \sum_jY_{ij}\beta'_j=\frac{(Yw)_i}{\lambda\Lambda Z_x}=\beta_i .
\]
We henceforth identify elements with their images.

\subsection{The conditional expectations}
We first compute the defect of unitarity for the matrices
$V^{bi}$ in (\ref{eq:V}). For a leaf $i$ it comes from the
normalizing factors in (\ref{eq:first}). For a bridge $i$ it comes
from those in (\ref{eq:second}).

\begin{lemma}\label{lem:V}
For fixed $F$, uniformly for $b\in F$ and $i$ all of whose incident
vertices belong to $F$, we have
\[
               \|V^{bi}(V^{bi})^*-I\|\longrightarrow0
                            \quad\text{as }r\to\infty .
\]
\end{lemma}
\begin{proof}
Let $i=c\in\cL_a$. Since $w_c=h_a$, the blocks of $V^{bc}$ are
\[
 V^{bc}_{a,j}=W^{ab}_{cj}\quad(j\in\cL_b),\qquad
 V^{bc}_{a,B}=
 \left(\frac{w_B X_{ab}}{h_b\sum_{b'\in B}X_{ab'}}\right)^{\frac{1}{2}}
 W^{ab}_{cB}\quad(B\ni b).
\]
Subtracting the first identity in (\ref{eq:fill}) gives
\[
 V^{bc}(V^{bc})^*-I
 =\sum_{B\ni b}\left(\frac{w_B X_{ab}}{h_b\sum_{b'\in B}X_{ab'}}-1\right)
 A^{ab}_{cB}.
\]
The projections are orthogonal. Each coefficient tends to zero by
(\ref{eq:asym}), since $\sum_{b'\in B}h_{b'}=w_B$.

Let $i=C$ be a bridge. There are only leaf inputs, and
$V^{bC}_{a,j}=\sqrt{\frac{h_a}{w_C}}\,W^{ab}_{Cj}$. Comparing each output
row with (\ref{eq:second}) gives
\[
 V^{bC}(V^{bC})^*-I
 =\bigoplus_{a\in C}
 \left(\frac{h_a\sum_{a'\in C}X_{a'b}}{w_C X_{ab}}-1\right)
 I_{\cH_{ab}} .
\]
Again (\ref{eq:asym}) gives convergence to zero. For fixed $F$
there are only finitely many ratios, all independent of $s$.
\end{proof}

To pass from these block estimates to the $L^2$ error we write
the difference of the two conditional expectations as a compression.
This keeps the bound independent of the number of summands. Outside
$F$ we only need to control the trace of the omitted blocks.

\begin{lemma}\label{lem:error}
Suppose that $F$ contains all vertices incident to any $i$ with
$F_i\ne0$. If $\|V^{bi}(V^{bi})^*-I\|\leq\eta$ whenever
$b\in F$ and $F_i\ne0$, then for every contraction
$z\in\cB(x)$ we have
\begin{equation}\label{eq:error}
 \|\bE_{\cA(x')}(z)-\bE_{\cA(x)}(z)\|_2^2
       \leq\eta^2+4\sum_{b\notin F}\frac{x'_b h_b}{Z_{x'}} .
\end{equation}
\end{lemma}
\begin{proof}
Write $D_b$ for the difference of the two expectations on $E'_b$.
By (\ref{eq:exp}) and (\ref{eq:embed}), the $(a,a')$ block of the
new expectation is
\[
 \sum_{i\ni a,a'}z^i_{aa'}\otimes
       \sum_{j\ni b}\pi_{bj}\, U^{aj}_{b,i}(U^{a'j}_{b,i})^* .
\]
By the normalization in (\ref{eq:V}),
\begin{equation}\label{eq:coefficient}
 \sum_{j\ni b}\pi_{bj}\, U^{aj}_{b,i}(U^{a'j}_{b,i})^*
 =\sqrt{\pi_{ai}\pi_{a'i}}\,
       \big(V^{bi}(V^{bi})^*\big)_{a,a'} .
\end{equation}
Replacing $V^{bi}(V^{bi})^*$ by $I$ gives the old expectation,
since the resulting block is
\[
 \delta_{aa'}\sum_{i\ni a}\pi_{ai}z^i_{aa}\otimes I_{\cH_{ab}}
 =\delta_{aa'}(\bE_{\cA(x)}z)_a\otimes I_{\cH_{ab}} .
\]

For $\xi=\bigoplus_a\xi_a$ with $\xi_a\in E_a\otimes\cH_{ab}$ set
\[
 J_b\xi=\bigoplus_{i:F_i\ne0}
       \left(\sum_{a\in i}\sqrt{\pi_{ai}}\,\xi_a\right)
 \ \in\ \bigoplus_{i:F_i\ne0}
       F_i\otimes\left(\bigoplus_{d\in i}\cH_{db}\right).
\]
Here $\xi_a$ is placed in the $(a,a)$ summand of the tensor product.
Thus
\[
 \|J_b\xi\|^2=\sum_a\left(\sum_{i\ni a}\pi_{ai}\right)\|\xi_a\|^2
 =\|\xi\|^2 .
\]
By (\ref{eq:coefficient}),
\[
 D_b=J_b^*
 \left(\bigoplus_{i:F_i\ne0}z_i\otimes
             \big(V^{bi}(V^{bi})^*-I\big)\right)J_b .
\]
Hence $\|D_b\|\leq\eta$ for $b\in F$. For $b\notin F$ contractivity
gives $\|D_b\|\leq2$. Taking the trace yields
\[
 \sum_b\frac{h_b}{Z_{x'}}\Tr(D_b^*D_b)
 \leq \sum_b\frac{x'_bh_b}{Z_{x'}}\|D_b\|^2
 \leq\eta^2+4\sum_{b\notin F}\frac{x'_bh_b}{Z_{x'}} .
 \qedhere
\]
\end{proof}

\subsection{The relative commutants}
It remains to find one column of the stochastic matrix with a
uniform lower bound. Fix a root vertex $o$ and a leaf
$j_0\in\cL_o$.
The edge $(o,j_0)$ corresponds to the unit of the entire $j_0$-block.
Its conditional expectation therefore depends only on the
multiplicities and the traces.

\begin{lemma}\label{lem:mix}
Suppose $x_o>0$ and $F$ contains every vertex incident to an $i$
with $F_i\ne0$. There exists $\gamma>0$ depending only on the
weighted graph such that, for all sufficiently large $r$, the
stochastic matrix $S$ of $\bE_{\cB(x)}$ from the new relative
commutant to the old one satisfies
\[
                 S((a,i),(o,j_0))\geq\gamma,\qquad
                                    (a,i)\in\Omega(x).
\]
\end{lemma}
\begin{proof}
Since $x'_o\geq X_{oo}x_o>0$, the $j_0$-block of $\cB(x')$
is nonzero. Let $p$ be its unit.
In (\ref{eq:embed}) the $i$-block occurs $Y_{ij_0}$ times in
this block. For $z$ supported on the $i$-block of $\cB(x)$,
\[
 \tau(zp)=\beta'_{j_0}\Tr(z_i\otimes I_{\cK_{ij_0}})
 =\frac{\beta'_{j_0}}{\beta_i}Y_{ij_0}\tau(z).
\]
Thus the value of $\bE_{\cB(x)}(p)$ at every edge $(a,i)$ is
\[
 S((a,i),(o,j_0))
 =\frac{h_oY_{ij_0}}{\Lambda w_i}.
\]
Substituting (\ref{eq:Ylocal}) and using (\ref{eq:asym}), we obtain
\begin{align*}
 i\in\cL_a:\quad
 &\frac{h_o}{h_a L_aL_o}
 \left((L_a+L_o)\frac{X_{ao}}{\Lambda}
                   -\frac{(XT)_{ao}}{\Lambda}\right)
 \longrightarrow h_o^2\,\frac{L_a+L_o-\lambda}{L_aL_o},\\*
 i\text{ a bridge}:\quad
 &\frac{h_o}{w_i L_o}\sum_{a'\in i}\frac{X_{a'o}}{\Lambda}
 \longrightarrow\frac{h_o^2}{w_i L_o}\sum_{a'\in i}h_{a'}
 =\frac{h_o^2}{L_o}.
\end{align*}
Since $L_o\leq\lambda$ and $L_a+L_o>\lambda$, we can take
\[
 \gamma=\frac{h_o^2}{2}\min_{a\in\cV}
             \frac{L_a+L_o-\lambda}{L_a L_o}>0 .
\]
There are finitely many possible $L_a$. The choice of $\gamma$ is
independent of $x$ and $F$, whereas the threshold for $r$ need only
work for the finitely many edges in $\Omega(x)$.
\end{proof}

We can now choose the parameters in order. The vector $h$ determines
how many levels to keep. Once these levels are fixed, increasing $r$
controls both the error on them and the trace of their complement.

\begin{proof}[Proof of Theorem~\ref{thm:main}]
Start with $x^{(0)}=\delta_o$. Suppose that $x=x^{(n)}$ has
been obtained. Set $\varepsilon_n=2^{-n-1}$. Choose a finite set
$F$ consisting of initial levels and containing all vertices
incident to any $i$ with $F_i\ne0$. Enlarge $F$ so that
\[
                     4\sum_{b\notin F} h_b^2<\frac{\varepsilon_n^2}{4} .
\]
Since $\supp x\subset F$, we have $D_\Gamma x=|\Gamma|Qx$.
The spectral theorem used in (\ref{eq:asym}) gives
\[
 \frac{x'}{\Lambda}=\left(\frac{T}{\lambda}\right)^r Qx\longrightarrow
                  \langle x,h\rangle h=Z_xh\quad\text{in }\ell^2(\cV).
\]
Thus by Cauchy--Schwarz and $Z_{x'}=\Lambda Z_x$,
\[
 \sum_b\left|\frac{x'_bh_b}{Z_{x'}}-h_b^2\right|
 \leq\frac{1}{Z_x}\left\|\frac{x'}{\Lambda}-Z_xh\right\|_2
 \longrightarrow0.
\]
The ratios in Lemmas~\ref{lem:V} and~\ref{lem:mix} and the
vector $\frac{x'}{\Lambda}$ are independent of $s$. Thus we may first
choose $r$ sufficiently large and then take $s$ and the
isometries given by Proposition~\ref{prop:array} so that
\[
 4\sum_{b\notin F}\frac{x'_bh_b}{Z_{x'}}<\frac{\varepsilon_n^2}{2},
 \qquad
 \|V^{bi}(V^{bi})^*-I\|\leq\frac{\varepsilon_n}{2},
 \qquad S((a,i),(o,j_0))\geq\gamma
\]
for $b\in F$ and $(a,i)\in\Omega(x)$. This covers every $i$
with $F_i\ne0$, since some $a\in i$ then has $x_a>0$.
Put $x^{(n+1)}=x'$ and
use (\ref{eq:embed}). By (\ref{eq:error}) in Lemma~\ref{lem:error}, for $\|z\|\leq1$,
\[
 \|\bE_{\cA(x')}(z)-\bE_{\cA(x)}(z)\|_2^2
 \leq\frac{\varepsilon_n^2}{4}+\frac{\varepsilon_n^2}{2}
 <\varepsilon_n^2 .
\]
Moreover,
\[
 x^{(n+1)}_o\geq X_{oo}x^{(n)}_o
 \geq (T_{oo})^r x^{(n)}_o\geq L_o x^{(n)}_o .
\]
Thus $x^{(n)}_o>0$ at every step and $\dim\cA(x^{(n)})\to\infty$.

For $\cA_n=\cA(x^{(n)})$ and $\cB_n=\cB(x^{(n)})$ we have verified
(\ref{cond:mix}) and (\ref{cond:error}) of Proposition~\ref{prop:limit},
with $\sum_n\varepsilon_n=1$.
Condition (\ref{cond:index}) holds by Lemma~\ref{lem:pp}. Proposition~\ref{prop:limit}
therefore gives an irreducible inclusion
$\cN\subset\cM$ of index $\lambda$ with $\cM$ isomorphic to $\cR$.
This completes the proof.
\end{proof}

\begin{remark}
The bridges in Figure~\ref{fig:graph} specify the links in the
finite-dimensional inclusions (\ref{eq:finite}). The argument
leaves the principal graph of the limiting subfactor undetermined.
\end{remark}

\appendix

\section{The choice of the links}\label{app:returns}

We prove Lemma~\ref{lem:choice} before reversing any links.
At a low step there is no choice. We pass directly from one high
step to the next, since the number of intervening low steps has
just two possible values. For a fixed choice of high step
the resulting map is fractional linear on each of two intervals. The aim is to choose the high steps
so that the product of the derivatives grows exponentially.

We record the state either just before or just after a high
step. In each coordinate we choose a quadratic polynomial so that
one branch has expansion factor one away from the zeros of the
polynomial. Long runs of that branch then contribute no loss.
The two coordinates let us do this for different branches.

\subsection{The return to a high step}
By (\ref{eq:steps}) the derivative is $\frac{2p}{x^2}$ at each step,
whose reciprocal is the factor in (\ref{eq:summable}). If the
construction terminates, (\ref{eq:summable}) is automatic.
All bounds below may depend on $f$.

Recall that $m$ is the first integer with $L^m(1+f)\geq a$.
Indeed,
\[
 x(L(x)-x)=(x-1)(2-x)+fx>0\qquad(1\leq x\leq2).
\]
If $L^m(1+f)=a$, take the ordinary root, $m$ low steps and
the terminal A. Otherwise
\[
 L^m(1)<a<L^m(1+f)<2
\]
by $L(1)=1+f$ and $L(a)=2$, using the continuous extension of $L$.
There is a unique $0<c<1$ such that
\[
                       L^m(1+fc)=a .
\]
Starting at $1+fu$, $0\leq u\leq1$, the number of low steps is
$m$ for $u\geq c$ and $m+1$ for $u<c$. In the latter case use
$L^{m+1}(1)=L^m(1+f)>a$. At $u=c$ the next high step is the
terminal A. This count applies also to the initial state, where
$u=1$ or $\frac{1}{2}$.

Immediately before a nonterminal high step use the coordinate
\[
 z=\frac{\frac{2}{x}-1}{f}\in(0,1),\qquad J_p(x)=1+f(1-pz).
\]
We impose the rule that the next high step after B must be A.
We call a high step free if it is the first or if the preceding
high step was A. At a free step we may take B
if $z<\frac{1}{2}$ and may terminate with B if $z=\frac{1}{2}$.
Put $e=1-c$. If $w=pz$, the next high coordinate is
\begin{equation}\label{eq:return-branches}
 \Phi(w)=
 \begin{cases}
 \displaystyle\psi(w)=\frac{2c+(1+fc)w}{2-(1-fc)w},&0\leq w<e,\\[6pt]
 \displaystyle\chi(w)=\frac{w+c-1}{2-w+fe(1-w)},&e<w\leq1 .
 \end{cases}
\end{equation}
At $w=e$ take the $m$ low steps and the terminal A. We use
one-sided limits at the endpoints of the two branches.

To verify (\ref{eq:return-branches}), the matrix for $L$ is
$\left(\begin{smallmatrix}3+f&-2\\1&0\end{smallmatrix}\right)$.
Its $(m+1)$-st power is a linear combination of this matrix
and the identity. It is not scalar since $L^{m+1}(1+fc)=2$.
Hence
\[
 L^{m+1}(x)=\frac{(3+f+v)x-2}{x+v},\qquad
 v=f-1+\frac{2f^2c}{1-fc},
\]
where the value of $v$ follows by substituting $1+fc$.
Writing $u=1-w$, we obtain
\[
 \frac{\frac{2}{L^m(1+fu)}-1}{f}
 =\frac{2+f-L^{m+1}(1+fu)}{f}=\psi(w).
\]
One more application of $L$ changes this expression to
$\frac{\psi(w)-1}{2-f(\psi(w)-1)}=\chi(w)$.
Thus, away from termination, one return is given by
\[
  1+fu \xrightarrow{\ L^{m+\mathbf1_{\{u<c\}}}\ }
   \frac{2}{1+fz}\xrightarrow{\ J_p\ }1+fu',
  \qquad z=\Phi(1-u),\quad u'=1-pz .
\]
The ordinary root therefore starts at $z=c$ and the double
root at $\Phi(\frac{1}{2})$ unless it terminates.

We now explain how to check (\ref{eq:summable}) in either
coordinate. At a switching point we always differentiate the
chosen fractional linear branch. The rule selecting the branch
may itself be discontinuous. If $z_{k+1}=S_k(z_k)$ are successive
returns, cancellation of the intermediate weights gives
\begin{equation}\label{eq:return-product}
 \prod_{k=0}^{n-1}\frac{S_k'(z_k)P(z_k)}{P(z_{k+1})}
 =\frac{P(z_0)}{P(z_n)}\prod_{k=0}^{n-1} S_k'(z_k)
\end{equation}
for any weight $P$ positive along the orbit. We call each
factor on the left an expansion factor. The same identity holds
in the coordinate $u$. For fixed $f$ the two coordinate functions
$x\mapsto\frac{\frac{2}{x}-1}{f}$ and $x\mapsto\frac{x-1}{f}$ have derivatives of
absolute value between $\frac{1}{2f}$ and $\frac{2}{f}$ on $[1,2]$.
Thus the product of branch derivatives in the original variable
differs from the product on the right by a bounded endpoint factor.

Group the returns into blocks of bounded length. It suffices
that $P$ be bounded above and away from zero at block endpoints
and that the expansion factors on each block have product at
least $1+\eta$ for some $\eta>0$. Indeed each return takes at
most $m+2$ individual steps, and $\frac{2p_i}{x_i^2}\geq\frac{1}{2}$. If each
block takes at most $D$ individual steps, (\ref{eq:return-product})
therefore gives
\[
 \prod_{i<j}\frac{x_i^2}{2p_i}
       \leq C_f(1+\eta)^{-\left\lfloor \frac{j}{D}\right\rfloor}.
\]
Here $C_f$ absorbs the initial steps, the incomplete block and
the two changes of coordinates.

\subsection{Returns in the coordinate before a high step}
Suppose first that $c\leq0.555$. We use the coordinate $z$
and choose the weight so that a high A on the first branch
contributes a factor of one. Put
\[
 d=\frac{c}{1-fc},\qquad Q(z)=2c-(1-fc)z(1-z).
\]
Substituting (\ref{eq:return-branches}) gives
\begin{align}
 \psi(z)-z&=\frac{Q(z)}{2-(1-fc)z},\qquad
 Q(\psi(z))=\psi'(z)Q(z),\label{eq:return-Q}\\
 2Q(z)-Q(2z)&=2(1-fc)(d-z^2),\notag\\
 2\chi'(z)Q(z)&=Q(2y)+2y(fy+2),\qquad y=\chi(z).
 \label{eq:return-chi}
\end{align}
In particular, a high A using $\psi$ has expansion factor one
for $P=|Q|$ away from the zeros of $Q$. For a high A using
$\chi$, with $y=\chi(z)$, we have
\begin{align}
 \chi'(z)Q(z)-Q(y)&=(1+fe)y^2+2y-c,\label{eq:return-single}\\
 \frac{2\psi'(2y)\chi'(z)Q(z)}{Q(\psi(2y))}
 &=1+\frac{2y(fy+2)}{Q(2y)} .\label{eq:return-double}
\end{align}
We use the last identity when the next high step is B with
$2y<e$ and $Q(2y)>0$.

The two thresholds below come from the fixed points of $\psi$.
By (\ref{eq:return-Q}) they satisfy $z(1-z)=2d$. The roots
coincide at $d=\frac{1}{8}$. At $d=\frac{1}{9}$ they are $\frac{1}{3}$ and $\frac{2}{3}$,
so doubling the smaller root gives exactly the larger one.
This is where the choice of a B step changes.

\smallskip
\noindent\emph{Case 1. $d<\frac{1}{9}$.}
Write $2b$ for the larger root of $z(1-z)=2d$. Then
\[
 \frac{1}{3}<b<\frac{1}{2},\qquad d=b(1-2b),\qquad 1-2b<b<2b<e .
\]
In fact the two roots are fixed by $\psi$, which is increasing
and satisfies $\psi(e)=1$. Put $u_0=\psi(b)$. By
(\ref{eq:return-Q}) we have $u_0<b$, and
\[
 (3\psi(b)-1)(2-(1-fc)b)
 =\frac{2(1-2b)(3b-1)(1+bf)}{1+fd}>0 .
\]
Use the double root. Its first high coordinate $\psi(\frac{1}{2})$ lies
in $[u_0,2b]$. On this interval take
\[
 S(z)=
 \begin{cases}
 \psi(2z)&u_0\leq z\leq b\quad\text{(B)},\\
 \psi(z)&b<z\leq2b\quad\text{(A)} .
 \end{cases}
\]
Both images lie in $[u_0,2b]$. After B the new coordinate exceeds
$b$, since $\psi(2u_0)>\psi(\frac{2}{3})\geq\frac{1}{2}$. Thus the next high
step is A.

Here $P=-Q$ is positive on $[u_0,2b)$ and vanishes at $2b$.
For B we have
\[
 S'(z)P(z)-P(S(z))
 =2\psi'(2z)(1-fc)(z^2-d)>0
\]
uniformly, since $z\geq u_0>\frac{1}{3}>\sqrt d$. For A the difference
is zero. To include $2b$ use $P_\varepsilon=P+\varepsilon$.
By compactness the B factors are at least $1+\eta$ for some
$\eta>0$ and all sufficiently small $\varepsilon>0$.
On a closed interval ending at $2b$ we have $\psi'>1$ uniformly,
since $2b$ is the larger simple fixed point. For fixed
$\varepsilon>0$ the A factors there are uniformly above one by
\[
 \frac{\psi'(z)P_\varepsilon(z)}{P_\varepsilon(\psi(z))}
 =1+\frac{\varepsilon(\psi'(z)-1)}{P_\varepsilon(\psi(z))}.
\]
On the rest of $[b,2b]$ these factors tend uniformly to one as
$\varepsilon\downarrow0$. A run of A steps in this remaining
interval has bounded length, since $z-\psi(z)$ has a positive
lower bound there. The run is followed by B. Choose $\varepsilon$
small enough that each such run together with its B has product
at least $1+\frac{\eta}{2}$. This proves the required expansion.

\smallskip
\noindent\emph{Case 2. $\frac{1}{9}\leq d\leq\frac{1}{8}$.}
Use the ordinary root. We start at the free value $c\leq\frac{1}{8}$
and construct blocks returning to a free value in $[0,\frac{5}{16}]$.
Write $J(z)=\psi(2z)$ for a B step on the first branch.
For $0\leq z<1$,
\[
 \psi(z)=\frac{2d+(1+2fd)z}{2+2fd-z}
 \leq\frac{\frac{1}{4}+z}{2-z},
\]
since the middle expression is a weighted average of $z$ and
$\frac{2d+z}{2-z}$ and the right hand side is at least $z$.
In particular
\[
 \psi(2c)\leq\frac{2}{7},\qquad \psi(\psi(2c))\leq\frac{5}{16},\qquad
 2\psi\left(\frac{1}{3}\right)\leq\frac{7}{10}<e .
\]

For $d>\frac{1}{9}$ use high A steps until the first $z\geq\frac{1}{3}$.
This takes bounded time by (\ref{eq:return-Q}), since $Q$ is
positive on $[0,\frac{1}{3}]$. The crossing lies in $[\frac{1}{3},\psi(\frac{1}{3})]$,
where $z<\sqrt d$. Indeed for $r=\sqrt d$,
\[
 2d+\frac{1}{3}-\left(2-\frac{1}{3}\right)r=2\left(r-\frac{1}{3}\right)\left(r-\frac{1}{2}\right)<0 .
\]
Now take B. We have $\frac{2}{3}\leq2z\leq\frac{7}{10}$, so $Q(2z)>0$ and
$J(z)>\frac{2}{3}$. The expansion factor for $P=|Q|$ is
\[
 \frac{J'(z)Q(z)}{Q(J(z))}
 =1+\frac{2(1-fc)(d-z^2)}{Q(2z)},
\]
uniformly above one.

For $d=\frac{1}{9}$ put $b=\frac{1}{3}$, so $Q$ has roots $b,2b$.
Use high A steps until the first $z\geq\frac{1}{4}$. Again their number
is bounded. Since $\psi(\frac{1}{4})\leq\frac{2}{7}$, we have
$\frac{1}{4}\leq z\leq\frac{5}{16}$. Take B. The image of this interval under
$J$ is a compact subinterval of $(b,2b)$. For $\frac{b}{2}<z<\frac{e}{2}$,
$z\ne b$, we have
\[
 \frac{J'(z)|Q(z)|}{|Q(J(z))|}
 =\frac{2|Q(z)|}{|Q(2z)|}=\frac{2b-z}{2z-b}.
\]
On $(b,2b)$ the iterates of $\psi$ decrease to $b$,
uniformly on the compact image just obtained since $\psi$ is
increasing. The first B factor is at least
$\frac{2b-\frac{5}{16}}{\frac{10}{16}-b}=\frac{17}{14}$. Take a fixed number of high A
steps, at least one, so that the next input lies in $(b,\frac{e}{2})$
and its B factor exceeds $\frac{9}{10}$. This is possible since the
displayed ratio tends to one as $z\downarrow b$. The product
of the two B factors is then at least $(\frac{17}{14})(\frac{9}{10})>1$.
The second B sends the resulting compact interval strictly above
$2b$.

In both cases we are now a positive distance above the larger
root of $Q$ (the double root if $d=\frac{1}{8}$). Use high A steps until $z\geq e$. Their number is
bounded by (\ref{eq:return-Q}), since $Q$ has a positive
minimum on the closed interval traversed above its larger root.
At equality terminate. Otherwise
take A using $\chi$, then B using $J$ at $y=\chi(z)\in(0,c)$,
then one A using $\psi$. This includes an A after the preceding
B even if its output already exceeded $e$. By
(\ref{eq:return-double}) the last three steps have product at
least one, since $2y\leq2c\leq\frac{1}{4}$. We end at
$\psi(J(y))\leq\frac{5}{16}$. Thus the blocks expand uniformly and
$Q$ is strictly positive on their set of endpoints.

\smallskip
\noindent\emph{Case 3. $d>\frac{1}{8}$ and $c\leq0.555$.}
Now $Q>0$ on $[0,1]$. Start at the ordinary root. Use high A
steps until $z\geq e$. As $\psi(z)-z$ has a positive lower
bound on $[0,e]$, the waiting time is bounded. At equality
terminate. Otherwise take A using $\chi$ and write $y=\chi(z)$.
We will either end the block at $y$ or take one B before ending
the block. In either case the next crossing uses at least one A.

If $c\leq0.52$, take B for $y<\frac{e}{2}$. The factor of the block is
then given by (\ref{eq:return-double}). For $y\geq \frac{e}{2}$ omit B.
By (\ref{eq:return-single}) the excess is bounded below by
\[
 (1+fe)y^2+2y-c\geq \frac{(1-c)^2}{4}+1-2c>0 .
\]
For $0.52<c\leq0.555$ we have $f<0.56$. Indeed $f\geq0.56$
would imply $m=0$ and $c=\frac{1-f}{f(1+f)}<0.52$.
In this range omit B for $y\geq0.30$, where
$(1+fe)y^2+2y-c\geq0.09+0.60-0.555>0$.
For $y<0.30$ take B. If $2y<e$ use
(\ref{eq:return-double}), and at equality terminate.
For $2y>e$ this B uses $\chi$ again. Put $\gamma=1+c+fce$.
By (\ref{eq:return-chi}),
\begin{align*}
 &2\chi'(2y)\chi'(z)Q(z)-Q(\chi(2y))\\
 &\quad=\chi'(2y)\big(Q(2y)+2y(fy+2)\big)-Q(\chi(2y))\\
 &\quad=\frac{\gamma\big((12+4fe)y-(4+4fe-2f)y^2-2-e-fe\big)}
                  {(2-2y+fe(1-2y))^2}.
\end{align*}
The quadratic in the numerator increases on $[\frac{e}{2},0.30]$.
At $\frac{e}{2}$ its value is
\[
 2e+\frac{fe^2}{2}-c(1+c+fce)>0 .
\]
Indeed, with $c=1-e$ this expression increases in $e$ and
decreases in $f$ on $[0.445,0.48]\times[0,0.56]$, and its
value at $(0.445,0.56)$ is greater than $0.005$. The two
partial derivatives are $3+2c+f(e+2ce-c^2)>0$ and
$e(\frac{e}{2}-c^2)<0$, respectively.

In both ranges a block factor can approach one only in
(\ref{eq:return-double}) with $y\downarrow0$. The next block
then starts at $\psi(2y)\to c$. If the first crossing from $c$
hits $e$ exactly, the ordinary root gives a finite sequence.
Otherwise the same finite number of iterations of $\psi$ gives
a strict crossing, bounded away from $e$, throughout a
neighborhood of $c$. Thus in every two consecutive blocks at least one value of
$y$ is bounded away from zero. Pairing consecutive blocks now
gives uniform expansion as required in (\ref{eq:return-product}).

\subsection{Returns in the coordinate after a high step}
Suppose now that $0.555<c<1$. Then $0<e<0.445$ and again
$f<0.56$. We use the ordinary root. As $c$ approaches one,
the interval $w>e$ on which $\chi$ is used becomes large.
To treat repeated returns on this branch together, switch to
the coordinate $u$ just after a high step, starting at $u=1$.
The next high coordinate is $\Phi(1-u)$. Thus a return ending
with A sends $u$ to $1-\Phi(1-u)$, given by
\begin{equation}\label{eq:return-EW}
 \begin{aligned}
 E(u)&=\frac{e+(2+fe)u}{1+(1+fe)u}&& (u<c),\\
 W(u)&=\frac{2(u-c)}{1+fc+(1-fc)u}&& (u>c).
 \end{aligned}
\end{equation}
At $u=c$ we terminate with A after $m$ low steps.
The initial return is $W(1)=e$, and $0\leq W(u)\leq e<c$.
If $y=E(u)>\frac{1}{2}$ and the choice is free, we can end the
return with B instead, giving $K(u)=2E(u)-1$. We take an A
after every such B. Outside $[0,c)$ we use $E$ only as a rational function in
estimates.

Set
\[
 P(u)=e+(1+fe)u(1-u),\qquad \gamma=1+c+fce .
\]
By (\ref{eq:return-EW}) we have $E(c)=1$ and
\[
 E'(u)P(u)=P(E(u)),\qquad
 E(u)-u=\frac{P(u)}{1+(1+fe)u}.
\]
Thus consecutive $E$ returns have factor one and their number
is bounded for fixed $e$. We index the factor for $K$ by the
prospective output $y=E(u)$ and the factor for $W$ by its input
$y$. Thus $\rho_K(y)=\frac{K'(u)P(u)}{P(2y-1)}$ and
$\rho_W(y)=\frac{W'(y)P(y)}{P(W(y))}$.
Direct substitution gives
\begin{align}
 \rho_K(y)&=\frac{2P(y)}{P(2y-1)}
 =1+\frac{e+2(1+fe)(1-y)^2}{P(2y-1)},\label{eq:return-K}\\
 \rho_W(y)&=\frac{2\gamma P(y)}
              {(1+fc+(1-fc)y)^2P(W(y))}.\label{eq:return-W}
\end{align}
On $[c,1]$ the function $\rho_W$ decreases to $\rho_W(1)=\frac{1}{2}$,
since $c>\frac{1}{2}$ and $W(y)\leq e<\frac{1}{2}$. Writing $r=1-y$ gives
\begin{align}
 \rho_W(y)-1&=\frac{\gamma(4r-(1-fc)r^2-2e)}
                  {(2-(1-fc)r)^2P(W(y))},\label{eq:return-gain}\\
 \rho_K(y)\rho_W(2y-1)-1
 &=\frac{\gamma r(2+fr)}
 {(1-(1-fc)r)^2P(W(2y-1))}\qquad(2y-1\geq c).
 \label{eq:return-KW}
\end{align}
In particular for $h=1-\frac{e}{2}$ we have
\begin{equation}\label{eq:return-h}
 \rho_W(h)=1-\frac{e(1-fc)}{12-e+fe(3-e)}>1-\frac{e}{11} .
\end{equation}

The first return $W(1)=e$ leaves a free choice below $c$.
Starting there, plan successive $E$ returns up to the first
prospective output $y\geq c$. We want to return to a free
choice below $c$ with a net gain. A $W$ returns us below $c$
but may have factor less than one. The threshold $h$ is chosen
so that replacing the last $E$ by $K$ still allows a $W$
precisely when $2y-1>c$, that is, $y>h$.
Whenever we reach $c$ exactly, we terminate as above.
If $y>h$, replace the last $E$ by $K$ and append $W$.
The product is greater than one by (\ref{eq:return-KW}).
At $y=h$ we can terminate by taking $K$, since $2h-1=c$.
For $c<y\leq1-0.54e$, keep the last $E$ and append $W$.
The gain is uniform for fixed $e$, since
\[
 4r-(1-fc)r^2-2e\geq0.16e-0.54^2e^2>0 .
\]
It remains to give the choices when
\begin{equation}\label{eq:return-window}
                        1-0.54e<y<h .
\end{equation}
In this interval we can either change an earlier $E$ to $K$ or
extend the block beyond the crossing. In the latter case we
use that $\rho_W(y)\geq\rho_W(h)>1-\frac{e}{11}$ if we keep the last
$E$ and then take $W$.

\smallskip
\noindent\emph{Case 1. $0<e\leq0.26$.}
Let $s$ be the input of the last planned $E$. Then $s>\frac{1}{2}$,
since
\[
 E\left(\frac{1}{2}\right)\leq
 \frac{1+0.26+\frac{0.56\cdot0.26}{2}}{1.5+\frac{0.56\cdot0.26}{2}}
 <1-0.54\cdot0.26 .
\]
There is a preceding $E$ giving the output $s$. Initially this
follows from $u=e<\frac{1}{2}$, and after a $W$ it follows from
$W(u)\leq e$. Change this preceding $E$ to $K$, then take the
forced $E$. Its output $z$ satisfies
\[
 z=E(2s-1)\leq2E(s)-E(1)<2h-1=c
\]
by concavity and $E(1)>1$. If $E(z)<c$, end the block at $z$.
This ensures that a preceding $E$ will again be available at
the next crossing. If $E(z)>c$, take $E$ then $W$ when
$E(z)\leq h$, and $K$ then $W$ otherwise. In the former case
use $\rho_W(E(z))\geq \rho_W(h)$, and in the latter use
(\ref{eq:return-KW}). By (\ref{eq:return-K}) the product for
the whole block is at least
\[
           \left(1+\frac{e}{e+\frac{1+fe}{4}}\right)\left(1-\frac{e}{11}\right)>1 .
\]

\smallskip
\noindent\emph{Case 2. $0.26<e\leq0.30$.}
Replace the last $E$ by $K$, take the forced $E$ to
$z=E(2y-1)$, then take $W$. At the next prospective output
$v=E(W(z))$ take $K$ instead, then the forced $E$ to
$w=E(2v-1)$. Append $W$ if $w>c$. To check these choices, use
\[
 1-z=\frac{2-e-2y}{1+(1+fe)(2y-1)}<0.015,\qquad
 0.24<z-c\leq W(z)\leq e .
\]
Indeed $0.838<y<0.87$ by (\ref{eq:return-window}), so the
numerator in $1-z$ is less than $0.08e\leq0.024$ and the
denominator exceeds $1.676$. Also $W(z)\geq z-c$ for $c<z<1$.
For $0\leq u<c$, $E(u)$ increases in $u,e$ and $fe$ when
the last two are treated as independent parameters.
Since $fe\leq0.168$, we get
\begin{align*}
 \frac{1}{2}<\frac{0.26+0.48}{1.24}<v
 &\leq\frac{0.30+2.168\cdot0.30}{1+1.168\cdot0.30}<0.705,\\
 w&\leq\frac{0.30+2.168\cdot0.41}{1+1.168\cdot0.41}<0.82 .
\end{align*}
If the last $W$ is used then $\rho_W(w)>1$ by
(\ref{eq:return-gain}), since $4\cdot0.18-0.18^2-0.60>0$.
Also
\[
 \rho_K(y)\geq\frac{2(e+0.11)}{e+\frac{1.168}{4}}>1.33,\qquad \rho_K(v)>1.8 .
\]
For the latter bound use
\[
 P(v)-P(2v-1)=(1+fe)(1-v)(2-3v).
\]
This is nonnegative for $v\leq\frac{2}{3}$. Otherwise it exceeds
$-\frac{1.168\cdot0.115}{3}$ and $P(2v-1)\geq0.26+\frac{2}{9}$.
The product of the block factors is therefore at least
$1.33\cdot(\frac{1}{2})\cdot1.8>1$.

\smallskip
\noindent\emph{Case 3. $0.30<e<0.445$.}
Keep the last $E$ and append $W$. The next prospective output
is $v=R(y)$, where $R=E\circ W$. We claim
\[
 \frac{1}{2}<v<0.76,\qquad
 v<0.65\ \text{if }e\leq0.35,\qquad
 v<0.70\ \text{if }e\leq0.40 .
\]
Indeed $W(y)\geq y-c>0.46e$, so
\[
 v>E(0.46e)\geq\frac{1.92e}{1+0.46e}>\frac{1}{2} .
\]
On the other hand $R$ is increasing and
\[
 R(y)<R(h)=\frac{e(8-e+3fe-fe^2)}{4+e+fe+fe^2}.
\]
Writing the quotient as $\frac{N}{D}$, its derivative in $f$ equals
$\frac{4e^2(1-2e)}{D^2}>0$. For the derivative in $e$ use
$N'>7$, $D\geq4$, $N<4.1$ and $D'<2.1$ to get
$N'D-ND'>0$. Taking $f=0.56$ and $e=0.35,0.40,0.445$,
respectively, gives $R(h)<0.65,0.70,0.76$ in the three ranges.

Whenever $v>0.70$, keep the $E$ and append $W$, replacing
the prospective output $v$ by $R(v)$. This is allowed since
$e>0.40$ and hence $v>c$. The new value is still below
$0.76$, since $v<0.76<h$. It exceeds $\frac{1}{2}$, since
$W(0.70)\geq0.70-c>0.10$ and $E(0.10)>\frac{1}{2}$.
End the block if ten such repetitions are made. Each contributes
a factor $\rho_W(v)>1.006$. In fact, in (\ref{eq:return-gain}) we have
\[
 4r-(1-fc)r^2-2e\geq0.96-0.24^2-0.89=0.0124,\qquad
 \gamma\geq1.555,\qquad P\leq0.445+\frac{1.25}{4} .
\]
The block factor is at least $(1-\frac{e}{11})1.006^{10}>1$ by
(\ref{eq:return-h}).

If instead $0.65<v\leq0.70$, then $e>0.35$ and $v>c$.
Keep the $E$, append $W$ and end the block. The same bound with
$r\geq0.30$ gives $\rho_W(v)>1.10$.
Finally, if $\frac{1}{2}<v\leq0.65$, replace this $E$ by $K$ and take
the forced $E$ to
\[
 w=E(2v-1)\leq E(0.30)
 \leq\frac{0.445+2.25\cdot0.30}{1+1.25\cdot0.30}<0.82 .
\]
Append $W$ if $w>c$. We have $\rho_K(v)\geq2$ since $v<\frac{2}{3}$.
When $W$ is used, $1-fc\geq0.608$ and $c<w<0.82$, so
(\ref{eq:return-W}) gives
\[
 \rho_W(w)\geq
 \frac{2\cdot1.555}{(2-0.18\cdot0.608)^2}
 \frac{e+0.14}{e+\frac{1.25}{4}}>0.60 .
\]
Both endings give a block factor uniformly above one, since
$(1-\frac{e}{11})\min\{1.10,2\cdot0.60\}>1$.

\smallskip
\noindent\emph{Uniform expansion.}
All blocks have bounded length for fixed $f$, and a $K$ is
followed by $E$ or $W$ before another $K$. Only the block
ending in $K,W$ with $y>h$ can have factor tending to one.
By (\ref{eq:return-KW}) this requires $y\uparrow1$, and the
next block then starts at $W(2y-1)\to e$. If the first planned
crossing from $e$ reaches $c$ exactly, the initial sequence
terminates. Otherwise that crossing lies strictly between $c$
and $1$. The same holds with a uniform margin for all starting
points sufficiently close to $e$, by continuity of the finitely
many iterates involved. Thus every two consecutive blocks have
product uniformly above one. Grouping the blocks in pairs and using
(\ref{eq:return-product}) proves (\ref{eq:summable}).

\subsection{A low A followed by a high A}
It remains to check the additional bound in Lemma~\ref{lem:choice}
when $f\geq\frac{3}{5}$. In this case
\[
 m=0,\qquad c=\frac{1-f}{f(1+f)}\leq\frac{5}{12}<0.52 .
\]
Since both initial values $u=1,\frac{1}{2}$ exceed $c$, either root
starts with a high step. Thus a low step can occur only on a
return using $\chi$. At the boundary $w=e$ the terminal A has no
preceding low step, since $m=0$.

When $d<\frac{1}{9}$ there are no $\chi$ returns. For
$\frac{1}{9}\leq d\leq\frac{1}{8}$ the high step after a $\chi$ return is
always B. For $d>\frac{1}{8}$, a low A at $x$ followed by a high A
requires $y=\chi(z)\geq \frac{e}{2}$, by the rule for $c\leq0.52$.
Since $\frac{e}{2}\leq y\leq c$, we have $c\geq\frac{1}{3}$. Substituting for
$c$ gives $f^2+4f\leq3$, hence $f\leq\sqrt7-2$. Also
$fe\geq(\frac{3}{5})(1-\frac{5}{12})=\frac{7}{20}$. As $L(x)=\frac{2}{1+fy}$, we obtain
\[
 L(x)-1=\frac{1-fy}{1+fy}
 \leq\frac{2-fe}{2+fe}\leq\frac{33}{47}
 <6-2\sqrt7\leq2(1-f).
\]
This completes the proof of Lemma~\ref{lem:choice}.

\section*{Declaration of generative AI use}
During the preparation of this work, the authors used generative AI
tools to improve the language and readability of the manuscript and
to assist with developing and checking mathematical arguments.
The authors reviewed and revised the AI-assisted content and verified
the mathematical statements and proofs. The authors take full
responsibility for the accuracy and integrity of the manuscript.

\bibliographystyle{abbrv}
\bibliography{references}
\end{document}